\documentclass[11pt,a4paper,reqno]{amsart}
\usepackage[T1]{fontenc}
\usepackage{lmodern}
\usepackage[width=155mm,height=233mm,heightrounded,centering]{geometry}
\usepackage{mathtools,amssymb,mathrsfs}
\usepackage{microtype}
\DeclareMicrotypeSet[expansion]{papertext}{encoding={T1},family={rm*,sf*}}
\UseMicrotypeSet[expansion]{papertext}
\usepackage{tikz}
\usetikzlibrary{arrows.meta,calc}
\usepackage[bookmarksnumbered,hidelinks,pdfencoding=auto,psdextra]{hyperref}
\hypersetup{pdftitle={Calibrations and rigidity of the level sets of the Allen-Cahn equation},
 pdfauthor={Dimitrios Gazoulis},pdfsubject={Weighted perimeter, one-dimensional symmetry and curvature estimates}}
\allowdisplaybreaks[2]
\numberwithin{equation}{section}
\newtheorem{theorem}{Theorem}[section]
\newtheorem{lemma}[theorem]{Lemma}
\newtheorem{proposition}[theorem]{Proposition}
\newtheorem{corollary}[theorem]{Corollary}
\theoremstyle{remark}
\newtheorem{remark}[theorem]{Remark}
\newcommand{\R}{\mathbb R}
\newcommand{\Sn}{\mathbb S^{n-1}}
\newcommand{\dd}{\,\mathrm{d}}
\newcommand{\ds}{\,\mathrm{d}\mathcal H^{n-1}}
\newcommand{\eps}{\varepsilon}
\newcommand{\Om}{\Omega}
\newcommand{\PP}{\mathscr P}
\newcommand{\EE}{\mathcal E}
\newcommand{\LL}{\mathcal L}
\newcommand{\II}{\mathrm{II}}

\newcommand{\Div}{\operatorname{div}}
\newcommand{\tr}{\operatorname{tr}}

\newcommand{\sm}{\mathbin{\triangle}}

\newcommand{\arx}[1]{\href{https://arxiv.org/abs/#1}{\texttt{arXiv:#1}}}
\newcommand{\doi}[1]{\href{https://doi.org/#1}{\nolinkurl{#1}}}
\begin{document}

\title[Calibrations and rigidity for the Allen--Cahn equation]{Calibrations and Sharp rigidity of level sets for the Allen--Cahn equation}
\author[D. Gazoulis]{Dimitrios Gazoulis}
\date{}

\begin{abstract}
In this work we study the minimality of the level sets of solutions
of the Allen--Cahn equation. We prove that an entire solution $u$ is a one-dimensional if and only if, for some
$0\le a< 1$ and almost every $s\in(a,1)$, the set $\{u<s\}$ minimizes perimeter with respect to a bounded, positive, continuous density. Also, an appropriate condition on the mean curvature along a normal curve suffices to determine the form of the solution.
Furthermore, we establish pointwise estimates for the curvatures
of the level sets in terms of the difference in Modica's inequality.
As an application, we establish an \(L^1\) curvature estimate on stable solutions from which we deduce the stationarity of the limiting varifold associated with the Allen-Cahn equation.
Finally, we obtain sharp estimates for the size of the
neighborhood of a point in which the solution is monotone in a
direction and the level set through this point is a graph, provided
that Modica's inequality is nearly an equality at this point.
\end{abstract}
\maketitle

\section{Introduction}\label{intro}

Let $u$ be a smooth solution of
\begin{equation}\label{introPDE}
                 \Delta u=W'(u)
\end{equation}
in an open set $\Om\subset\R^n$. We are interested in the following question. Given the equation of $u$, can we find a perimeter functional for which the set
\[
           E=\{x\in\Om:u(x)<0\}
\]
is a minimizer? We are concerned with the Allen--Cahn equation
\begin{equation}\label{AC}
 \Delta u=u^3-u,\qquad -1<u<1,\qquad W(s)=\frac14(1-s^2)^2,
\end{equation}

In order to illustrate one of the main ideas of this work, let us assume that
\begin{equation}\label{introass}
             u W'(u)\ge 0,\qquad |\nabla u|>0
\end{equation}
We denote the ball with center $x$ and radius $r$ by $B_r(x)$ and write $B_r$ when $x=0$. Let $B_r$ with $\overline B_r\subset\Om$. We consider a set $F$ obtained from $E$ by changing it in a compact subset of $B_r$. We take first the boundaries to be smooth. Set
\[
 q=|\nabla u|,\qquad X=\nabla u,\qquad
 \PP_q(F,B_r)=\int_{\partial F\cap B_r}q(x)\ds .
\]

\smallskip
\noindent\emph{Claim.} Under \eqref{introass}, $\PP_q(E,B_r)\le \PP_q(F,B_r)$.

\begin{proof}[Proof of the claim]
Let $\nu_E$ and $\nu_F$ denote the exterior unit normals. Since $u$ increases as we cross the zero level in the direction of $\nabla u$, we have
\[
 \nu_E=\frac{\nabla u}{|\nabla u|}\quad\text{on }\partial E\cap B_r.
\]
It follows that $X\cdot\nu_E=q$ on $ \partial E \cap B_r $. On the other hand $X\cdot\nu_F\le q$ on $\partial F\cap B_r$, by the Cauchy--Schwarz inequality. Hence
\begin{align}
 \PP_q(F,B_r)-\PP_q(E,B_r)
 &\ge\int_{\partial F\cap B_r}X\cdot\nu_F\ds
           -\int_{\partial E\cap B_r}X\cdot\nu_E\ds \notag\\
 &=\int_{F\setminus E}\Div X\dd x
           -\int_{E\setminus F}\Div X\dd x . \label{firstflux}
\end{align}
Indeed, by the divergence theorem in $F\cap B_r$ and $E\cap B_r$ the integrals on $\partial B_r$ cancel, since the sets agree near $\partial B_r$. The integrals over $E\cap F$ cancel as well. If necessary we use a slightly smaller ball meeting the two boundaries transversally and still containing the perturbation.

Now, in $F\setminus E$ we have $u\ge0$, whereas in $E\setminus F$ we have $u<0$. The zero level set has volume zero. Consequently, by \eqref{introPDE} and \eqref{introass}, the first integral in the last line of \eqref{firstflux} is nonnegative and the second is nonpositive since $ \Div X $ has the same sign as $ u $. This proves the claim.
\end{proof}

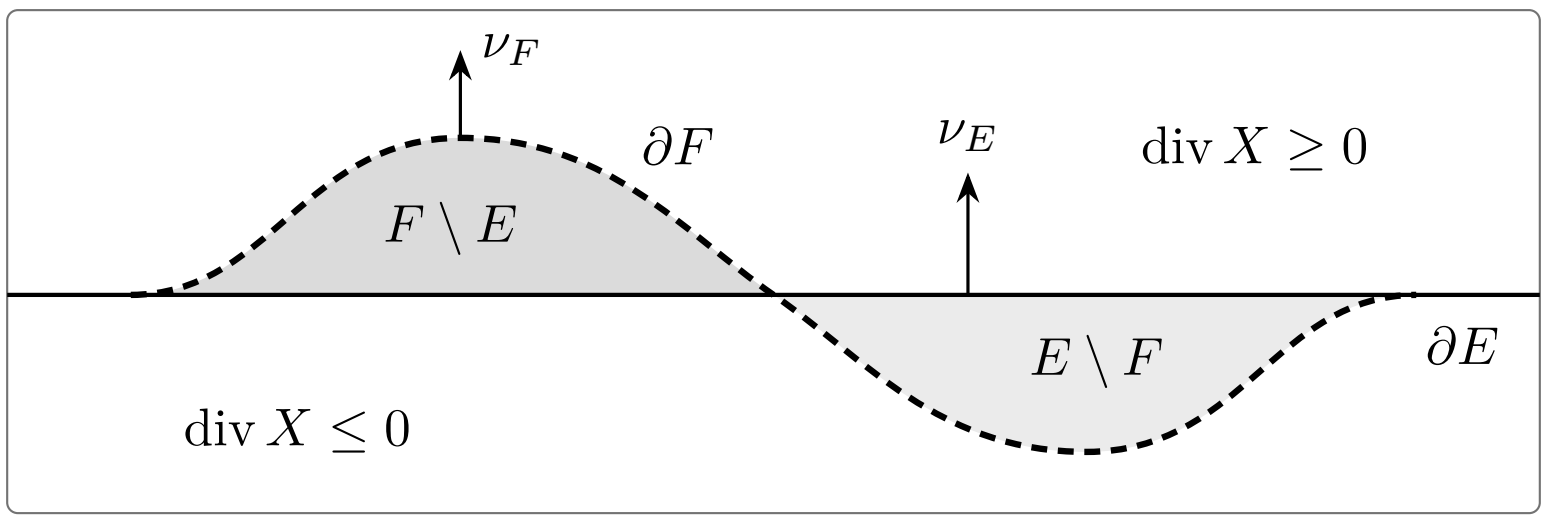
\begin{figure}[ht]
\centering
\begin{tikzpicture}[x=1.09cm,y=.88cm,>=Stealth,font=\small]
\draw[rounded corners=2pt,black!55] (-4.65,-1.64) rectangle (4.65,2.14);
\fill[black!14] (-3.9,0) .. controls (-3.05,0) and (-2.85,1.18) .. (-1.9,1.18)
 .. controls (-1,1.18) and (-.55,.47) .. (0,0) -- cycle;
\fill[black!8] (0,0) .. controls (.55,-.47) and (1,-1.18) .. (1.9,-1.18)
 .. controls (2.85,-1.18) and (3.05,0) .. (3.9,0) -- cycle;
\draw[thick] (-4.65,0) -- (4.65,0);
\draw[very thick,densely dashed] (-3.9,0) .. controls (-3.05,0) and (-2.85,1.18) .. (-1.9,1.18)
 .. controls (-1,1.18) and (-.55,.47) .. (0,0)
 .. controls (.55,-.47) and (1,-1.18) .. (1.9,-1.18)
 .. controls (2.85,-1.18) and (3.05,0) .. (3.9,0);
\node at (-1.96,.5){$F\setminus E$};
\node at (1.96,-.5){$E\setminus F$};
\node at (2.92,1.10){$\Div X\ge0$};
\node at (-2.89,-1.02){$\Div X\le0$};
\draw[->,semithick] (1.18,0) -- (1.18,.92) node[above]{$\nu_E$};
\draw[->,semithick] (-1.9,1.18) -- (-1.9,1.84) node[right]{$\nu_F$};
\node at (4.18,-.38){$\partial E$};
\node at (-.58,1.12){$\partial F$};
\end{tikzpicture}
\caption{The sets lie below the respective curves. 
}
\label{comparisonfig}
\end{figure}

For the Allen--Cahn equation, however, we have
\[
          uW'(u)=-u^2(1-u^2)<0\qquad\text{for }0<|u|<1 .
\]
Thus both signs that we used in the proof of the claim are reversed. The field $-X$ would have the desired sign of the divergence, but would give $(-X)\cdot\nu_E=- | \nabla u|$ on $\partial E$.

The observation is that we may change the equation without changing any
of the level sets. Indeed, let $ \varphi : \mathbb{R} \rightarrow \mathbb{R} $ be a smooth function with $\varphi(0)=0$ and $\varphi'>0$. Then
\[
 \frac{\Delta\varphi(u)}{\varphi'(u)}
       =-u(1-u^2)+\frac{\varphi''(u)}{\varphi'(u)}|\nabla u|^2 .
\]
Taking $0<\theta<\inf_{B_r}|\nabla u|$ and $(\log\varphi')'(s)=s/\theta^2$,
we obtain, with $\varphi'(0)=1$,
\begin{equation}\label{fieldfirst}
 X=e^{u^2/(2\theta^2)}\nabla u,\qquad
 \Div X=u\,e^{u^2/(2\theta^2)}
             \left(\frac{|\nabla u|^2}{\theta^2}-1+u^2\right).
\end{equation}
Now $\Div X$ has the sign of $u$. Applying the previous calculation to $\varphi(u)$
proves that $E$ minimizes perimeter in $B_r$ with density $|X|$. Notice that $X=\nabla u$ on the zero level set.

\par\goodbreak
The argument above is a calibration for the zero level set. Observe that
the density was chosen for this particular level set. Let us now consider the
one-dimensional solution
\begin{equation}\label{plane}
     u(x)=h(e\cdot x-b),\qquad h(t)=\tanh(t/\sqrt2),\quad e\in\Sn,\quad b\in\R .
\end{equation}

For $ u$ defined in \eqref{plane}, all the level sets are hyperplanes and the
density can be taken to be independent of the level. It is natural to ask
the following question.

\smallskip
\noindent\emph{If the sublevel sets of a nonconstant entire solution of \eqref{AC} minimize
perimeter with respect to the same bounded positive continuous density,
are the level sets necessarily hyperplanes?}

\smallskip
We prove that it suffices to consider the level sets on one side of the
transition. Moreover, we may restrict ourselves to competitors which
contain the given sublevel set. Throughout the paper $n\ge2$ and we write
\[
 E_s=\{u<s\},\qquad \Sigma_s=\{u=s\},\qquad
 \PP_g(F,V)=\int_{\partial^*F\cap V}g(x)\ds .
\]
Here $\partial^*F$ is the reduced boundary of a set of locally finite perimeter.
For a smooth set it is just the usual boundary, and $\mathcal H^{n-1}$ is the $(n-1)-$Hausdorff measure. We write $\PP$ when $g=1$. The notation $K\Subset V$ means
that $\overline K$ is compact and contained in $V$. $ \\ $

\begin{theorem}\label{rigid}
Let $u\in C^2(\R^n)$ be a solution of \eqref{AC}. The following assertions are equivalent.
\begin{itemize}
\item[\rm (i)] $u$ is given by \eqref{plane}.
\item[\rm (ii)] For some $0\le a<1$, the set $U=\{u>a\}$ is nonempty and
there exists a bounded continuous function $g:U\to(0,\infty)$ such that,
for almost every $s\in(a,1)$,
\begin{equation}\label{outmin}
  \PP_g(E_s,V)\le \PP_g(F,V)
  \quad\text{if }\ E_s\subseteq F,\quad F\setminus E_s\Subset V\Subset U .
\end{equation}
Here $V$ is open and $F$ has locally finite perimeter in $U$.
\item[\rm (iii)] There exists a regular normal curve $\gamma:[0,\infty)\to\R^n$
with $u(\gamma(0))>0$ such that
\begin{equation}\label{onecurve}
 \gamma'(t)=\nu(\gamma(t)),\qquad
 \inf_{T>0}\int_0^T\kappa(\gamma(t))\dd t>-\infty,\qquad
 \nu=\frac{\nabla u}{|\nabla u|},\quad\kappa=\Div\nu .
\end{equation}
\end{itemize}
\end{theorem}
$ \\ $

The proof of Theorem~\ref{rigid} is given in Section~4. In Subsection~4.1, we establish (iii) $\Rightarrow$ (i). Subsection~4.2 addresses the difficulty arising from the presence of critical points and prepares the proof of (ii) $\Rightarrow$ (iii), which is carried out in Subsection~4.3. Finally, the implication (i) $\Rightarrow$ (ii) follows directly from the calibration of parallel hyperplanes in \eqref{tiltplane}.

A regular normal curve stays in $\{|\nabla u|>0\}$. Our convention for the
mean curvature $\kappa$ is the sum of the principal curvatures with the normal
pointing towards increasing values of $u$. Thus (iii) allows changes of sign
of the mean curvature. In (ii) we impose no condition on the critical points
of $u$ and no uniform positive lower bound on $g$.

The point in (iii) is that we need information along only one normal
curve to determine information about the entire solution. Let us indicate how the two apparently different assumptions are related. Enlarging the sublevel sets amounts to \emph{decreasing} the function $u$.
Integrating \eqref{outmin} in $s$ and differentiating in the direction of
a nonpositive test function gives
\[
                         \Div(g\nu)\ge0\quad\text{in }U .
\]
It is important that this inequality holds across the critical set. We
prove in Lemma \ref{critical} that a critical point in $U$ would contradict $\Delta u<0$ there.
We then follow a normal curve and show that the zero level set is
contained in a half-space. The conclusion follows from the half-space
theorem of Hamel, Liu, Sicbaldi, Wang and Wei \cite{HLSWW} for $n\le3$
and the recent result of Lee \cite{Lee} in arbitrary dimension.

Our second question concerns a solution for which equality in Modica's
inequality is nearly attained at one point. Set
\begin{equation}\label{defz}
 z=h^{-1}(u)=\frac{1}{\sqrt2}\log\frac{1+u}{1-u},\qquad
 d=1-|\nabla z|^2=1-\frac{2|\nabla u|^2}{(1-u^2)^2}.
\end{equation}

For \eqref{plane}, $z$ is the signed distance from the zero level set. For any
entire solution, Modica's estimate \cite{Mod} gives $0\le d\le1$.
Moreover, by Caffarelli, Garofalo and Seg\`ala \cite{CGS}, if $d$ vanishes
at one point then \eqref{plane} holds. 
We observe that the same conclusion holds
if, along one curve as in (iii), we replace the bound on the integral
of the mean curvature by
\[
                    \int_0^\infty d(\gamma(t))\,dt<\infty .
\]
In fact \eqref{onecurve} implies this last condition.
Suppose now that $d(x_0)$ is small.
How far from $x_0$ can we still assert that the level set is a graph?

\begin{theorem}\label{radii}
Let $u$ be an entire solution of \eqref{AC} and let $x_0\in\R^n$ be such that
\[
  \delta=1-\frac{|\nabla u(x_0)|^2}{2W(u(x_0))}
\]
is positive and sufficiently small, and set $ e=\frac{\nabla u(x_0)}{|\nabla u(x_0)|}. $

Then there exists $r=r(n,\delta)$, with
\[
  r\sim\frac{1}{2\sqrt2}\log\frac1\delta
  \qquad\text{as }\delta\downarrow0,
\]
such that the following hold.
\begin{itemize}
\item[\rm (i)] The solution $u$ is strictly increasing in the direction
$e$ in $B_r(x_0)$ and
\[
  |\nabla z-e|\le\frac{C}{r}\qquad\text{in } B_r(x_0),
\]
where $C$ depends only on $n$.
\item[\rm (ii)] The level set $\{u=u(x_0)\}\cap B_{2r}(x_0)$ is a single
graph in the direction $e$.
\end{itemize}
The leading constants are optimal, even if $u(x_0)=0$.
\end{theorem}

The proof of Theorem~\ref{radii} is given in Section~\ref{graph} and relies on the discrepancy and curvature estimates established in Section~\ref{curv}. In Subsection~6.1, we prove (i) and explain how restricting the endpoints of a segment to the same level set allows us to double the radius of control. This observation is
used in Subsection~6.2 to establish the single-graph property in (ii). Finally, in Subsection~6.3, we prove the optimality of the leading constants by considering one-dimensional periodic solutions of the Allen--Cahn equation.
The periodic solutions of $u''=u^3-u$ exhibit exactly this
difference, as we shall see in Figure~\ref{periodic}.
In Sections~\ref{cal} and~\ref{energy} we apply the calibration to the
perimeter and to the energy, respectively (see Theorem~\ref{identity}). 

In Section \ref{curv} we obtain, for stable solutions of \eqref{AC}, an $L^1$ analogue of the pointwise estimate of Wang and Wei \cite{WW2} for the mean curvature of the level sets. More precisely, under the
assumptions of Corollary \ref{cor:individual-levels}, we have in any dimension, for every
$s\in[-b,b]$ and sufficiently small $\varepsilon>0$,
\[
 \int_{\Sigma_s\cap B_1}|\kappa|\,d\mathcal H^{n-1}
       \leq C\varepsilon,\qquad
 \int_{\Sigma_s\cap B_1}|\mathrm{II}|^2\,d\mathcal H^{n-1}
       \leq C,\qquad
 \Sigma_s=\{u_\varepsilon=s\}.
\]
Here $C$ is independent of $s$ and $\varepsilon$ and we do not assume an a priori bound on $|B(u_\varepsilon)|$. We would like to point out that an estimate obtained by integration with respect to the levels does not give, for instance, the estimate on the zero level set. It is by considering the flux through $\{u_\varepsilon=s\}$ that we
obtain the above inequalities for each level separately.
As an application of these estimates, the first variation of each of these hypersurfaces is of order at most $\varepsilon$ and in Corollary \ref{cor:stationarity-levels} we prove that the limiting varifold associated to the Allen-Cahn equation is stationary (see also Appendix \ref{Appendix} and \cite{BethuelBook,HT}).

Although we restrict ourselves to the classical Allen–Cahn equation, several of the arguments presented here apply also for a smooth double-well potential \(W\), with nondegenerate minima at \(\pm1\), \(W(\pm1)=0\), \(W>0\) in \((-1,1)\) and \(sW'(s)<0\) for \(0<|s|<1\). Moreover, several of the results seem that can be extended to more general equations such as for $ p- $Laplace phase transitions, but this might be a direction for a future work.

The relation of \eqref{AC} with minimal surfaces has been studied extensively.
We refer to \cite{ModMM,MM} for the variational limit, to Caffarelli and
C\'ordoba \cite{CC} for the convergence of the levels and to Hutchinson
and Tonegawa \cite{HT} for critical points of the energy. Farina and Valdinoci
studied the geometry of quasiminimizers in \cite{FVgeo} and obtained symmetry
results from the geometry of the limiting interface in \cite{FVlimit}.
For flatness and curvature estimates we refer to Savin \cite{Savin},
Wang \cite{WangInverse} and Wang and Wei \cite{WW1,WW2} (see also \cite
{AC,AAC,Figalli,CM20,FS25,GG,Gui26,LL,LWW20} to cite a few). 
Also, we refer to the proof of the minimality of the Simons cone by De Philippis and Paolini \cite{DP} for an elegant application of the calibration argument (see also Cabr\'e and Poggesi \cite[Chapter~1]{CP}).

One of the novelties in this work is that it provides a direct relationship between the level sets of solutions to \eqref{AC} and minimal surfaces that minimize the perimeter functional with density.

\section{Minimality of a level set}\label{cal}

Let $u$ solve \eqref{AC} in an open set $\Om\subset\R^n$. We first explain
the comparison in the introduction, keeping track of the difference of the
two perimeters. 

\subsection{The calibration argument}
Let $E,F$ be sets of locally finite perimeter in $\Om$ with
$F\sm E\Subset V\Subset\Om$, $V$ open. We identify sets which differ by
a null set. Suppose that $X$ is bounded and locally Lipschitz in $V$ and
\begin{equation}\label{match}
 |X|\le g\quad\text{in }V,\qquad X\cdot\nu_E=g\quad\text{on }\partial^*E\cap V,
\end{equation}
where $g$ is a bounded nonnegative continuous function. By the Gauss--Green
formula (see for example \cite[Chapter~15]{Maggi}), applied to the difference of the two
characteristic functions, we have
\begin{align}
 \PP_g(F,V)-\PP_g(E,V)
 &=\int_{\partial^*F\cap V}(g-X\cdot\nu_F)\ds \notag\\
 &\quad+\int_{F\setminus E}\Div X\dd x-\int_{E\setminus F}\Div X\dd x .
 \label{basic}
\end{align}
The first integral on the right is nonnegative. If, in addition, $\Div X$
is nonnegative outside $E$ and nonpositive in $E$, we obtain
$\PP_g(E,V)\le\PP_g(F,V)$ (Figure~\ref{comparisonfig}). Such a vector
field $X$ is called a calibration of $E$.

For example, let $E=\{e\cdot x<b\}$, $|e|=1$. Taking $X=e$ gives
\begin{equation}\label{tiltplane}
 \PP(F,V)-\PP(E,V)=\frac12\int_{\partial^*F\cap V}|\nu_F-e|^2\ds .
\end{equation}
Thus the difference of the two areas is given exactly by the variation
of the normal, since $2(1-e\cdot\nu_F)=|e-\nu_F|^2$.

For a regular zero level set \eqref{fieldfirst} establishes
minimality. Set $E=E_0$ and $g=e^{u^2/(2\theta^2)} |\nabla u|$, where
$0<\theta<\inf_V |\nabla u|$. Since $X=g\nu$ and $\nu_E=\nu$ on $\Sigma_0$, formula
\eqref{basic} becomes
\begin{align}
 \PP_g(F,V)-\PP_g(E,V)
 &=\frac12\int_{\partial^*F\cap V}g|\nu_F-\nu|^2\ds \notag\\
 &\quad+\int_{F\sm E}|u|e^{u^2/(2\theta^2)}
             \left(\frac{|\nabla u|^2}{\theta^2}-1+u^2\right)\dd x .
 \label{strict}
\end{align}
Since the regular level $\Sigma_0$ has measure zero, the last integral
is positive whenever $|F\sm E|>0$. Thus $E$ is the unique minimizer.

\subsection{The local minimality of the zero level}
We return to \eqref{AC}. If $x_0$ is a regular point of the zero level set, i.e.\ $u(x_0)=0$ and $\nabla u(x_0)\ne0$, continuity gives a ball $B_r$ about $x_0$ and a number $\theta>0$ such that $ | \nabla u| >\theta$ on $\overline B_r$. Utilizing the above calculations we have the following.

\begin{theorem}\label{ACcal}
Let $u$ be a solution to \eqref{AC} in a neighborhood of $\overline B_r$ and $0<\theta<\min_{\overline B_r} | \nabla u|$. Then $E=\{u<0\}$ minimizes the perimeter in $B_r$ with density
\[
                        g(x)=e^{u(x)^2/(2\theta^2)} | \nabla u|.
\]
More precisely, for every competitor $F$ with $F\sm E\Subset B_r$,
\begin{align}
 \PP_g(F,B_r)-\PP_g(E,B_r)
 &=\frac12\int_{\partial F\cap B_r}g|\nu_F-\nu|^2\ds \notag\\
 &\quad+\int_{F\sm E}e^{u^2/(2\theta^2)}|u|
           \left(u^2-1+\frac{| \nabla u|^2}{\theta^2}\right)\dd x , \label{firstex}
\end{align}
where $\nu=\nabla u/ | \nabla u|$.
\end{theorem}


\begin{remark}\label{rem:zero-sheets}
\textbf{(1)}
There is a simple geometric interpretation of $\PP_g$. If we multiply lengths at $x$ by $g(x)^{1/(n-1)}$, $\PP_g$ is the usual area for the conformal metric $g^{2/(n-1)}\sum_{i=1}^n\dd x_i^2 . \\ $
\textbf{(2)}
Let $\varepsilon^2\Delta u=u^3-u$ in $B_1$, $|u|<1$, $0<\varepsilon\le1$, and set
\[
 e_\varepsilon(u)=\frac{\varepsilon}{2}|\nabla u|^2+
             \frac{(1-u^2)^2}{4\varepsilon},\qquad
 V=B_{1/2}\cap\{|u|<b\},\quad 0<b<1 .
\]
Suppose that $\int_{B_1} e_\varepsilon(u)\,\mathrm{d}x\le\Lambda$ and that
\begin{equation}\label{eq:transition-lower}
                 \varepsilon|\nabla u|\ge m>0\quad\text{in }V .
\end{equation}
For stable solutions with the above energy bound, \eqref{eq:transition-lower}
holds uniformly for small $\varepsilon$ in dimension three by Chodosh and
Mantoulidis \cite[Remark~3.6 and Proposition~3.7]{CM20}, and in dimension
four by Florit-Simon and Serra \cite[Theorem~1.4, (7)]{FS25}. 
In dimensions up to seven, the recent
energy estimate of Gui et al.\ \cite[Theorem~1.1]{Gui26} and of Liu et al.\ \cite[Theorem~1.2]{LL}.
The dimension restriction for the
gradient bound is sharp. In $\mathbb R^8$ the saddle solution $U$ of
Cabr\'e and Terra \cite{CT09} satisfies $U(0)=0$ and $\nabla U(0)=0$.
Its stability was established in \cite{LL}
and its global minimality by Lee and Sarnataro \cite[Corollary~1.3]{LS26}.
\end{remark}

\subsection{The global minimality and the gradient estimate}

One can also make a comparison in the whole space if a reverse gradient
bound is available. Indeed, suppose
\[
           |\nabla u|^2\ge \frac c2(1-u^2)^2\quad\text{in }\R^n,\qquad c>0.
\]
Use $X=(1-u^2)^{-1/c}\nabla u$. A differentiation gives
\[
 \Div X=\frac{u(1-u^2)}{(1-u^2)^{1/c}}
             \left(\frac{2 | \nabla u|^2}{c(1-u^2)^2}-1\right).
\]
Thus $E_0$ minimizes perimeter with density $(1-u^2)^{-1/c}|\nabla u|$ against
arbitrary compact perturbations. The density need only be bounded on compact
sets in this argument.

The function $u$ defined in \eqref{plane} satisfies \eqref{AC} and
\[
 |\nabla u|=\frac{1-u^2}{\sqrt2}=\sqrt{2W(u)} .
\]
Even for this solution no positive $\theta$ works in all of $\R^n$. This suggests comparing the gradient with the gradient of the one-dimensional solution at the \emph{same value} of $u$.

\begin{proposition}\label{ACglobal}
Suppose that an entire solution of \eqref{AC} satisfies
\[
                  |\nabla u|^2\ge 2cW(u)\quad\text{in }\R^n
\]
for a constant $c>0$. Then $\{u<0\}$ minimizes the perimeter with density $g=| \nabla u|(1-u^2)^{-1/c}$ with respect to every compact perturbation.
\end{proposition}
\begin{proof}
Let $\varphi'(s)=(1-s^2)^{-1/c}$. Then
\[
 u\frac{\Delta\varphi(u)}{\varphi'(u)}
   =u^2\left(-(1-u^2)+\frac{2| \nabla u|^2}{c(1-u^2)}\right) \geq 0.
\]
In any fixed ball the range on its closure is a compact subset of $(-1,1)$, so all quantities are well defined. We conclude as in the proof of Theorem~\ref{ACcal}, with the same $\varphi$ in every ball.
\end{proof}

For the planar solution $c=1$ is allowed and $g=1/\sqrt2$ is constant. In this case the preceding proof reduces exactly to the proof of minimality of a hyperplane. In general the estimate of Modica is the upper bound $| \nabla u|^2\le2W(u)$. To apply Proposition~\ref{ACglobal} one needs a lower bound. We will derive such a bound from an assumption on the mean curvature close to the wells.

\par\goodbreak
\begin{remark}\label{sphere}
The use of a density is essential. For instance, take $r_0>0$ and solve
\[
 U''+\frac{n-1}{r}U'=U^3-U,\qquad U(r_0)=0,\quad U'(r_0)=1 .
\]
In a sufficiently thin annulus about $|x|=r_0$, $u(x)=U(|x|)$ satisfies
\eqref{AC} and $q>0$. Its zero level set is a sphere of mean curvature
$(n-1)/r_0$. Formula \eqref{strict} applies to the same variation with the indicated
density.
\end{remark}

\subsection{A density for several levels}
Near any regular point we may even calibrate all nearby levels with one
density. Take a small piece $S$ of the level set through the point and let
$\Phi_t(y)$ be the solution of
\[
               \frac{\mathrm d}{\mathrm dt}\Phi_t(y)=\nu(\Phi_t(y)),
                    \qquad \Phi_0(y)=y\in S .
\]
By transversality, $(y,t)$ are local coordinates. Set
\begin{equation}\label{transport}
 g(\Phi_t(y))=\exp\left(-\int_0^t\kappa(\Phi_\tau(y))\dd\tau\right).
\end{equation}
Then $\nabla g\cdot\nu=-g\kappa$, or equivalently $\Div(g\nu)=0$.
Consequently \eqref{basic} applies to every sublevel set in this
neighborhood, with both volume integrals zero.

This calculation explains why we ask for a \emph{bounded} density on a
whole phase in Theorem~\ref{rigid}. A density given by \eqref{transport}
increases when the normal curves come together. On a long curve this
increase may be arbitrarily large.

\section{A calibration for the Allen--Cahn energy}\label{energy}

Let
\[
 W(s)=\frac14(1-s^2)^2,\quad f(s)=\sqrt{2W(s)}=\frac{1-s^2}{\sqrt2}
 \quad(-1\le s\le1),\qquad G(s)=\int_0^s f(t)\dd t .
\]
We denote by
\[
                  \EE(v,V)=\int_V\left(\frac12|\nabla v|^2+W(v)\right)\dd x
\]
the Allen--Cahn energy in $V$. For $u=h(x_n)$ the energy per unit
area of the interface is
\[
  \int_{\R}\left(\frac12 h'(t)^2+W(h(t))\right)\dd t
       =\int_{-1}^1 f(s)\dd s=\frac{2\sqrt2}{3}.
\]
Indeed $h'=f(h)$, so the two terms in the integrand are equal.
For a competitor $v$ with $|v|\le1$ and the same trace as $u$, we have
\begin{equation}\label{flatenergy}
 \frac12|\nabla v|^2+W(v)
       =\frac12|\nabla v-f(v)e_n|^2+\partial_{x_n}G(v).
\end{equation}
The last term has the same integral for $v$ and $u$, whereas the square
vanishes for $u$. This is the usual proof of minimality for the planar
solution.

Recall the coarea formula (see for instance \cite[Chapter~13]{Maggi}) for $v\in H^1(V)$, $|v|\le1$, and $\psi$
bounded and Borel measurable,
\begin{equation}\label{coarea}
 \int_V\psi|\nabla v|\dd x=
       \int_{-1}^1\int_{\partial^*\{v<s\}\cap V}\psi\ds\dd s .
\end{equation}
For a smooth function $|\nabla v|$ cancels the thickness $\dd s/|\nabla v|$
of a layer at regular points. Applying \eqref{coarea} to the last term in
\eqref{flatenergy} we obtain the flux of $e_n$ through the levels of $v$,
integrated against $f(s)\dd s$. This is precisely the calibration in
\eqref{tiltplane}.

Recall that the \emph{flux} of a vector field $X$ across the boundary of a
set $E$ in $V$ is defined by
\[
\mathcal F_X(E,V):=
\int_{\partial^*E\cap V}X\cdot\nu_E\,d\mathcal H^{n-1},
\]
where $\nu_E$ denotes the exterior unit normal to $E$.
The flux measures the normal component of $X$
integrated over the surface and if $X$ calibrates
$E$ with respect to the density $g$ (i.e. satisfies \eqref{match} and the appropriate sign of divergence described in the previous section), then the flux coincides
with the weighted perimeter of $E$.

\subsection{The variable \texorpdfstring{$z$}{z} and the gradient estimate}
For an arbitrary solution of \eqref{AC} write $u=h(z)$ as in \eqref{defz}.
For the one-dimensional solution $h$ the
distance between the level sets $s_1<s_2$ is
\[
             h^{-1}(s_2)-h^{-1}(s_1)=\int_{s_1}^{s_2}\frac{\dd s}{f(s)} .
\]
Thus $z(x)$ is the signed distance from the origin to the point on the
real line where $h$ takes the value $u(x)$. Since $h'=f(h)$, we have
\begin{equation}\label{trans}
 \nabla u=f(u)\nabla z,\qquad
 R:=|\nabla z|=\frac{| \nabla u|}{f(u)} \qquad d:= 1- 2\frac{|\nabla u|^2}{(1-u^2)^2} ,\qquad \Delta z=-\sqrt2\,u d .
\end{equation}
For this change of variable see Wang \cite[Appendix~A]{WangInverse}.
Observe that equipartition of the energy amounts to the eikonal equation
$|\nabla z|=1$ (see also \cite{GE}). We now recall the Modica inequality and the implication of equality at a point.

\begin{lemma}[Modica \cite{Mod}, Caffarelli, Garofalo and Seg\`ala \cite{CGS}]\label{modica}
Let $u$ be an entire solution of \eqref{AC}. Then
\begin{equation}\label{mod}
        \frac12|\nabla u|^2\le W(u),\qquad\text{or equivalently}\qquad
                          |\nabla z|\le1 .
\end{equation}
If equality holds at one point, then $u(x)=h(e\cdot x-b)$ for some
$e\in\Sn$ and $b\in\R$.
\end{lemma}

In particular $|z(x)|\le\operatorname{dist}(x,\Sigma_0)$ if $\Sigma_0\ne\varnothing$ since $ z$ is $1-$Lipschitz and $ z(y)=0 $ for $ y \in \Sigma_0 $.
For the equality case in the above notation see also \cite[Lemma~2.1]{LL}.
For related results concerning $P$-functions we refer to \cite{GP}.
Note that $ d $ defined in \eqref{trans} is the difference in the pointwise gradient inequality of Modica stated above.

\subsection{The difference of two energies}
In place of the constant field $e_n$ in \eqref{flatenergy} we take
$X=\nabla z$. There are two quantities to take into account, $1-|X|^2$
and $\Div X$. Set
\begin{equation}\label{kernel}
 K(s,t)=\int_s^t(\tau-s)(1-\tau^2)\dd\tau,\qquad -1\le s,t\le1 .
\end{equation}

\begin{theorem}\label{identity}
Let $u$ be a solution of \eqref{AC} in $\Om$, $V\Subset\Om$ be a bounded Lipschitz
domain and $v-u\in H^1_0(V)$, $|v|\le1$. Then
\begin{equation}\label{exact}
 \EE(v,V)-\EE(u,V)+\int_V d \cdot \,K(u,v)\dd x
           =\frac12\int_V|\nabla v-f(v)\nabla z|^2\dd x .
\end{equation}
The right hand side vanishes only for $v=u$. If $u$ is entire,
\begin{equation}\label{almostenergy}
              \EE(u,V)\le\EE(v,V)+\frac12\int_V d\,|v-u|^2\dd x .
\end{equation}
where $d$ is defined in \eqref{trans}.
\end{theorem}
\begin{proof}
Set $X=\nabla z$. Then $ d =1 - | X|^2 $ and we have
\[
 \frac12|\nabla v|^2+W(v)
 =\frac12|\nabla v-f(v)X|^2+X\cdot\nabla G(v)+W(v)d .
\]
Subtract the corresponding identity for $u$, where the square is zero.
By \eqref{trans} and integration by parts,
\[
 \int_V X\cdot\nabla(G(v)-G(u))\dd x
       =-\int_V f'(u)d\,(G(v)-G(u))\dd x ,
\]
since $G(v)-G(u)$ has zero trace. The terms multiplying
$d$ combine to give
\begin{align*}
 W(v)-W(u)-f'(u)(G(v)-G(u))
   &=\int_u^v(f'(\tau)-f'(u))f(\tau)\dd\tau=-K(u,v).
\end{align*}
Since $0\le K(s,t)\le(t-s)^2/2$ by \eqref{kernel}, \eqref{almostenergy}
follows from Lemma~\ref{modica}.

If the square in \eqref{exact} vanishes, $w=v-u$ satisfies
$\nabla w=-(v+u)wX/\sqrt2$. Extend $w\in H^1_0(V)$ and the coefficient
by zero. On almost every line parallel to $e_1$, $w$ is locally absolutely
continuous, solves $w'=c(t)w$ with bounded $c$ and vanishes outside a
bounded interval. Hence $w=0$.
\end{proof}

\subsection{Separation of the levels and variation of the normals}
Set $F_s=\{v<s\}$. By \eqref{coarea} the right hand side of \eqref{exact} is
\begin{align}
 &\frac12\int_V\big(|\nabla v|-f(v)R\big)^2\dd x \notag\\
 &\hspace{12mm}+\int_{-1}^1 f(s)
    \int_{\partial^*F_s\cap V}(R-X\cdot\nu_{F_s})\ds\dd s ,
 \label{split}
\end{align}
where $ R$ is defined in \eqref{trans}. Indeed the difference of the two squares, including the factor $1/2$,
is $f(v)(R|\nabla v|-X\cdot\nabla v)$. Where $R>0$ we have
$R-X\cdot\nu_{F_s}=R|\nu-\nu_{F_s}|^2/2$.

To see the connection with \eqref{basic},
suppose that $v=u$ near $\partial V$ and use $g=R$, $E=E_s$ and $F=F_s$.
For almost every $s$, $X\cdot\nu_{E_s}=R$. Multiplication by $f(s)$ and
integration in $s$ give the volume contribution
\[
 \int_V\Div X\int_{-1}^1 f(s)
     \big(\mathbf1_{\{v<s\}}-\mathbf1_{\{u<s\}}\big)\dd s\dd x
              =\int_V\Div X\,(G(u)-G(v))\dd x .
\]
This is precisely the integration by parts in the proof. In particular for
\eqref{plane} the second line of \eqref{split} is the integral of the
ordinary perimeter excess \eqref{tiltplane} of the levels of $v$.
For a different calibration of the energy using a family of solutions and the associated $ P-$function
see \cite{AAC}.

\begin{remark}[Stability]\label{stab}
We recall the following inequality for stable solutions, see
\cite[Lemma~2.1]{LL}. For $\eta\in C_c^1(V)$,
\begin{equation}\label{stability}
 \int_V(1-u^2)^3d\,\eta^2\dd x\le\int_V(1-u^2)^2|\nabla\eta|^2\dd x .
\end{equation}
In our setting this is precisely the nonnegativity of the second variation
in \eqref{exact} in the direction $f(u)\eta$. We use \eqref{stability}
in Section~\ref{curv}.
\end{remark}

\section{Proof of Theorem \ref{rigid}}\label{rig}

We recall the following half-space theorem of Hamel, Liu, Sicbaldi,
Wang and Wei \cite[Theorem~1]{HLSWW} for $n\le3$ and of Lee
\cite[Theorem~1.1]{Lee} in arbitrary dimension.

\emph{If the zero level set of a nonconstant entire solution of \eqref{AC}
is contained in an open half-space, then \eqref{plane} holds.}

\subsection{From one curve to a half-space}
Suppose for a moment that there are points $y_j$ tending to infinity and a
constant $M$ such that
\begin{equation}\label{nearunit}
                      z(y_j)\ge |y_j|-M .
\end{equation}
Passing to a subsequence we may suppose that $y_j/|y_j|\to e\in\Sn$.
For each fixed $x$, by \eqref{mod},
\begin{align*}
 z(x)&\ge z(y_j)-|y_j-x|
      \ge\frac{2x\cdot y_j-|x|^2}{|y_j|+|y_j-x|}-M .
\end{align*}
Letting $j\to\infty$ we obtain $z(x)\ge e\cdot x-M$ in $\R^n$. In particular
\[
                  \Sigma_0\subset\{e\cdot x\le M\}\subset\{e\cdot x<M+1\}.
\]
The solution is nonconstant by \eqref{nearunit}, so the half-space theorem
gives \eqref{plane}.

Let us see how \eqref{onecurve} yields \eqref{nearunit}. Along $\gamma$ write
a dot for differentiation with respect to arc length. Since $\nabla z=R\nu$,
\begin{equation}\label{normal}
       \dot z=R,\qquad \dot u= | \nabla u|>0,\qquad
       \dot R+\kappa R=\Div(R\nu)=-\sqrt2\,u d .
\end{equation}
With $J(t)=\exp(\int_0^t\kappa(\gamma(\tau))\dd\tau)$ this reads
\begin{equation}\label{JR}
              \frac{\mathrm d}{\mathrm dt}(JR)=-\sqrt2\,u J d .
\end{equation}
By (iii), $J\ge c>0$. Also $u\ge u(\gamma(0))=:u_0>0$. As $JR$ is
nonnegative, integration gives
\[
  \sqrt2\,c u_0\int_0^T d(\gamma(t))\dd t
       \le R(\gamma(0))-J(T)R(\gamma(T))\le1 .
\]
Recall that $0\le R\le1$. Therefore $1-R\le d$ and
\begin{equation}\label{loss}
   z(\gamma(T))=z(\gamma(0))+T-\int_0^T(1-R(\gamma(t)))\dd t\ge T-C .
\end{equation}
In particular $\gamma(T)$ leaves every compact set, and
$|\gamma(T)|\le|\gamma(0)|+T$ since $|\gamma'|=1$. This proves
\eqref{nearunit} with $y_j=\gamma(j)$ and proves (iii) $\Rightarrow$ (i).

Notice that we did not assumed that $u$ tends to $1$ along the curve.
This already follows from \eqref{loss}. We also see that for every
nonplanar solution and every complete forward regular normal curve
starting at a positive value,
\[
                 \int_0^T R(\gamma(t))\kappa(\gamma(t))\dd t
                             \longrightarrow-\infty .
\]
Indeed $\int_0^\infty d(\gamma(t))\dd t$ must be infinite by the same
argument and then we integrate the last equation of \eqref{normal}.
We note also the following consequence of
the proof above.

\begin{corollary}\label{RigidityDuality}
Let $u$ be an entire solution of \eqref{AC} and let
$\gamma:[0,\infty)\to\mathbb R^n$ be a regular normal curve with
$\gamma'=\nu(\gamma)$ and $u(\gamma(0))>0$. If $u$ is not of the form
\eqref{plane}, then
\[
 \int_0^\infty d(\gamma(t))\,dt=+\infty,\qquad
 \lim_{T\to\infty}\int_0^T R(\gamma(t))\,\kappa(\gamma(t))\,dt=-\infty .
\]
\end{corollary}

\subsection{The critical points}
In proving (ii) $\Rightarrow$ (iii) a difficulty arises at the critical
points of $u$. In fact, even for a family of parallel hyperplanes, the
normal may change sign across a critical level set. We shall use the fact
that $\Div(g\nu)\ge0$ holds in the sense of distributions throughout
$\{u>a\}$.

\begin{lemma}\label{critical}
Let $U=\{u>a\}\ne\varnothing$ with $0\le a<1$, and extend $\nu$ by zero
at the critical points. Suppose $g$ is positive and continuous in $U$ and
\begin{equation}\label{weakdiv}
 -\int_U g\nu\cdot\nabla\eta\dd x\ge0
             \qquad\text{for all }\ 0\le\eta\in C_c^\infty(U).
\end{equation}
Then $\nabla u$ does not vanish in $U$.
\end{lemma}
\begin{proof}
Suppose that $\nabla u(x_*)=0$ at some $x_*\in U$ and set $H_*=D^2u(x_*)$.
By \eqref{AC},
\[
                   \tr H_*=u(x_*)^3-u(x_*)<0 .
\]
In particular $H_*\ne0$. At every $y$ with $H_*y\ne0$, Taylor's formula in $ \nabla u $ gives
\[
 \nu(x_*+\rho y)=\frac{\rho H_*y+o(\rho)}{|\rho H_*y+o(\rho)|}
                        \longrightarrow Y(y):=\frac{H_*y}{|H_*y|}.
\]
The kernel of $H_*$ has measure zero. We set in \eqref{weakdiv} the function
$\eta((x-x_*)/\rho)$ with $0\le\eta\in C_c^\infty(\R^n)$, change variables
and divide by $\rho^{n-1}g(x_*)$, so 
\begin{equation}\label{PfLemmaweakdiveq1}
-\int_{\mathbb R^n}
\frac{g(x_*+\rho y)}{g(x_*)}
\nu(x_*+\rho y)\cdot\nabla\eta(y)\,dy
\geq0.
\end{equation}
Since \(g\) is continuous and positive, by dominated convergence we have
\begin{equation}\label{linfield}
                    \Div Y\ge0\qquad\text{in the sense of distributions in }\R^n .
\end{equation}

Off the kernel this is a pointwise inequality. Since $H_*$ is symmetric, it has an orthonormal basis of eigenvectors and
\[
 \Div Y(y)=\frac{\tr H_*}{|H_*y|}-\frac{H_*y\cdot H_*^2y}{|H_* y|^3}.
\]
At a unit eigenvector with nonzero eigenvalue $\lambda$ we find
$(\tr H_*-\lambda)/|\lambda|\ge0$. Hence every nonzero eigenvalue satisfies
$\lambda\le\tr H_*<0$. There can be only one, counted with multiplicity,
since otherwise their sum would be strictly less than $\tr H_*$. Thus,
$\operatorname{rank}H_*=1$.

After a rotation we are left with $Y(y)=-\operatorname{sgn}(y_1)e_1$.
This field points towards the plane $\{y_1=0\}$ from both sides. Indeed
\[
       -\int_{\R^n}Y\cdot\nabla\eta\dd y
             =-2\int_{\R^{n-1}}\eta(0,y')\dd y',
\]
which contradicts \eqref{linfield} for a nonnegative test function positive
at the origin.
\end{proof}

\begin{remark} \textbf{(1)}
The role of Lemma~\ref{critical} is to pass from the minimality of the level sets to the geometry of the normal flow. Indeed, the minimality with respect to a common density $g$ for all the level sets yields, the inequality $\Div(g\nu)\geq0$ in $U$. The Lemma \ref{critical} then excludes critical points in $U$, allowing us to follow the normal field indefinitely towards increasing values of $u$. It is along such a curve that the calibration inequality, together with the Allen--Cahn equation, leads to one-dimensional symmetry. $ \\ $
\textbf{(2)} In Lemma~\ref{critical} we used the equation only to get that
$\Delta u(x_*)<0$ at the critical point $x_*$. Thus, if $v\in C^2(V)$
in an open set $V$ and $g$ is positive and continuous in $V$, we have
\[
 \operatorname{div}\left(g\,\frac{\nabla v}{|\nabla v|}\right)\geq0
 \quad\hbox{in }\mathcal \; \textrm{in the sense of distributions}
 \quad\Longrightarrow\quad
 \Delta v(x)\geq0\quad \forall \;\: x \in \lbrace \nabla v = 0 \rbrace .
\]
Here again we extend the normal by zero at the critical points and it is essential to have the inequality in the whole of $V$.
\end{remark}

\subsection{From minimality to a normal curve}
Assume (ii) and let $0\le\eta\in C_c^\infty(U)$. Choose $V\Subset U$
containing its support. For small $t>0$, $a<u-t\eta<1$ on $V$ and
$E_s\subseteq\{u-t\eta<s\}$, with the two sets coinciding off
$\operatorname{supp}\eta$. We integrate \eqref{outmin} for $a<s<1$ and
apply \eqref{coarea} to obtain
\begin{equation}\label{leastgrad}
                    \int_V g|\nabla u|\dd x
                   \le\int_V g|\nabla u-t\nabla\eta|\dd x .
\end{equation}
Notice that the critical set in $U$ has measure zero. Indeed $\Delta u<0$,
so at each critical point some $u_{x_i x_i}\ne0$ and the critical set is locally
contained in the smooth hypersurface $\{u_{x_i}=0\}$.
Taking the right derivative at $t=0$ in \eqref{leastgrad}, by dominated
convergence with bound $g|\nabla\eta|$, gives \eqref{weakdiv}. Hence
$ | \nabla u| >0$ in $U$ by Lemma~\ref{critical}.

Let $\gamma'=\nu(\gamma)$, $\gamma(0)=x_0\in U$. Since $\dot u= | \nabla u| >0$
and $|\gamma'|=1$, at a finite maximal time the curve would have a limit
in $U$ and could be continued. Thus $\gamma$ is defined for all $t\ge0$.

If $g$ were differentiable, \eqref{weakdiv} would give
$(g(\gamma(t))J(t))'\ge0$. Let us verify this monotonicity for a
continuous density. Write $\Phi_t(y)$ for the flow of $\nu$ now starting at $y\in U$.
By uniqueness $\Phi_t$ is one-to-one and, by Liouville's formula
\cite[Chapter~3]{Teschl}, its Jacobian is
\[
  J(t,y)=\det D_y\Phi_t(y)
          =\exp\left(\int_0^t\kappa(\Phi_\tau(y))\dd\tau\right).
\]
For $0\le\psi\in C_c^\infty(U)$ transport $\psi$ by this flow, that is,
$\psi_t(\Phi_t(y))=\psi(y)$, extending by zero outside $\Phi_t(U)$.
These are smooth test functions, with supports in a compact subset
of $U$ on each bounded time interval. Since
$\partial_t\psi_t=-\nu\cdot\nabla\psi_t$, \eqref{weakdiv} implies
\[
          \frac{\mathrm d}{\mathrm dt}\int_U g\psi_t\dd x
                  =-\int_U g\nu\cdot\nabla\psi_t\dd x\ge0 .
\]
Changing variables we obtain
\[
 \int_U\big(g(\Phi_t(y))J(t,y)-g(y)\big)\psi(y)\dd y\ge0 .
\]
The expression in parentheses is continuous, so it is nonnegative at
every $y$. In particular
\begin{equation}\label{growth}
   J(t,x_0)\ge\frac{g(x_0)}{g(\gamma(t))}
                \ge\frac{g(x_0)}{\sup_U g}>0 .
\end{equation}
This implies (iii). 

Finally, for the part (i) $ \Rightarrow (ii) $, if $u$ is given by \eqref{plane}, then $\nu\equiv e$ and all its sublevel sets are parallel half-spaces. The constant vector field $X=e$ calibrates each of them for the ordinary perimeter. Hence, by \eqref{tiltplane}, condition (ii) holds with the common density $g\equiv1$. This completes the proof of Theorem~\ref{rigid}.

\begin{remark}
The proof gives a slightly more general formulation. One can replace
\eqref{outmin} by \eqref{weakdiv} for a bounded positive continuous density
on $U$. In fact, after \eqref{weakdiv}, an upper bound for $g$ along a
single forward curve suffices in \eqref{growth}. Replacing $u$ by $-u$
gives the corresponding statements near the negative phase.
\end{remark}

\begin{remark}
Note that there is a direct relationship between the mean curvature of the level sets and the difference
in Modica's inequality. Indeed, consider a regular normal curve $\gamma$ and let
\[
             P=W(u)-\frac12|\nabla u|^2
\]
Since
$\Delta u=\Div( | \nabla u| \nu)=W'(u)$, set $ q=| \nabla u| $ we have along $\gamma$
\[
       \dot q+ q \kappa=W'(u)
       \quad\text{and consequently}\quad
       \dot P= | \nabla u|\big(W'(u)-\dot q\big)=q^2\kappa .
\]
Thus, the variation of the discrepancy along the normal curves
is determined by the mean curvature of the level sets.
\end{remark}

\section{The mean curvature and the second fundamental form}\label{curv}

The two volume integrals in \eqref{basic} involve $\Div\nu=\kappa$.
On the other hand, by \eqref{trans} we have an expression for $\Div(R\nu)$. Thus we
have to estimate the normal derivative of $R$.

\subsection{An estimate for the relative discrepancy}
Throughout these two remaining sections \ref{curv} and \ref{graph}, we will use the following notation
\begin{equation}\label{notation}
A:=1-u^2, \qquad \textrm{and} \qquad p:=Ad,
\end{equation}
where $ d $ is defined in \eqref{trans}. Observe that
\begin{equation}\label{logA}
     \nabla\log A=-\sqrt2\,u\nabla z,\qquad
     |\nabla\log A|\le\sqrt2\quad\text{since } |\nabla z| \le1 .
\end{equation}
We shall need the local form of \eqref{local} and
a comparison which takes into account the values of $u$ at both points.

\begin{lemma}\label{locallemma}
Let $u$ solve \eqref{AC} in $B_4(x)$ and assume $|\nabla z|\le1$ there.
Then, with $C$ depending only on $n$,
\begin{equation}\label{local}
               | \nabla^2z(x)|^2+|\nabla d(x)|\le C d(x) .
\end{equation}
For an entire solution one has, for every $x,y\in\R^n$ and $\ell=|y-x|$,
\begin{equation}\label{prop}
             A(y)d(y)\le C(1+\ell)^{(n-1)/2}e^{\sqrt2\,\ell}A(x)d(x).
\end{equation}
\end{lemma}

\begin{proof}
We define $$\LL:=\Delta-2\sqrt2\,u\nabla z\cdot\nabla .$$ The equation for
$d$ (cf.~\cite[Lemma~2.1]{LL}) is
\begin{equation}\label{diffd}
             \LL d=2AR^2d-2 | \nabla^2 z|^2 .
\end{equation}
On the other hand, $\Delta A/A=2u^2-AR^2$. Thus, in computing $\Delta(Ad)$,
the terms containing $\nabla d$ cancel by \eqref{logA} and
\begin{equation}\label{p}
        \Delta p=(2u^2+AR^2)p-2A | \nabla^2 z|^2,\qquad 0\le 2u^2+AR^2\le2 .
\end{equation}

Since $\Delta p\le2p$ and $ p \geq 0 $, the weak Harnack inequality gives
\begin{equation}\label{Harnackforp}
\int_{B_1(x)}p\dd y\le Cp(x) .
\end{equation} 
Testing \eqref{p} with a nonnegative cutoff
in $B_1(x)$ equal to one on $B_{1/2}(x)$, we have
\begin{equation}\label{cutoff1}
2 \int_{B_1(x)} A | \nabla^2 z|^2 \eta dy \leq 2 \int_{B_1(x)} p \eta dy - \int_{B_1} \Delta p \eta dy
\end{equation}
and integrating by parts and utilizing \eqref{Harnackforp}, the right hand side of \eqref{cutoff1} can be bounded by $ C_1 p(x) $.
Now using \eqref{logA} to
compare $A$ with $A(x)$, we get $ e^{- \sqrt{2}} A(x) \leq A(y) \leq e^{ \sqrt{2}} A(x) $ in $ B_1(x) $, dividing by $ A(x) $ and using the fact that \eqref{Harnackforp} holds also for $ d $, we obtain
\begin{equation}\label{average}
                    \int_{B_{1/2}(x)}( | \nabla^2 z|^2+d)\dd y\le C d(x) .
\end{equation}
By interior $W^{2,s}$ estimates, $s>n$, followed by the Schauder
estimates in \eqref{trans}, $| \nabla^2 z|\le C$ in $B_2(x)$. The bound is uniform
since $|z-z(x)|\le4$ and $|\Delta z|\le\sqrt2$ in $B_4(x)$.

Differentiating $\Delta z=-\sqrt2\,ud$ twice and using
$d_{x_i x_j}=-2\nabla z\cdot\nabla z_{x_i x_j}-2 \sum_{k=1}^n z_{x_i x_k} z_{x_j x_k}$ gives
$|\LL z_{x_i x_j}|\le C(d+| \nabla^2 z|)$ and we calculate $ \LL | \nabla^2 z|^2 = 2 | \nabla^3 z|^2 + 2 \sum_{i,j}z_{x_i x_j} \LL z_{x_i x_j} $. Consequently
\[
  \LL | \nabla^2 z|^2 \ge -C(| \nabla^2 z|^2+d^2),\qquad \textrm{adding \eqref{diffd}, we have } \LL(| \nabla^2 z|^2+d)\ge-C(| \nabla^2 z|^2+d).
\]
since $ d^2 \leq d $. By the local maximum principle and \eqref{average},
$\sup_{B_{1/4}(x)}( | \nabla^2 z|^2 +d)\le Cd(x)$. In view of \eqref{p} and $ A(y) \leq CA(x) $,
$|p|+|\Delta p|\le Cp(x)$ on this smaller ball. The interior gradient
estimate, using also \eqref{logA} gives 
\begin{equation}\label{Gradestp,d}
|\nabla p(x)|\le Cp(x) ,\qquad \textrm{and } |\nabla d(x)|\le Cd(x) \:,
\end{equation}
which yield \eqref{local}. For the elliptic estimates see \cite{GT}.

Suppose now that $u$ is an entire solution. By Lemma~\ref{modica} we may assume
$d>0$, since otherwise $d\equiv0$. Denote by $m(t)$ the spherical
average of $p$ on $\partial B_t(x)$
\[
m(t)=\frac1{|\partial B_t(x)|}
\int_{\partial B_t(x)}p(x+ t \theta)\,d\mathcal H^{n-1}
\]
and let
\[
 H(t)=\frac{1}{|\Sn|}\int_{\Sn}e^{\sqrt2\,t\theta_1}\ds(\theta).
\]
Since $\Delta e^{\sqrt2 y_1}=2e^{\sqrt2 y_1}$, we have
\[
 (t^{n-1}m')'\le2t^{n-1}m,\qquad (t^{n-1}H')'=2t^{n-1}H .
\]
It follows that $(t^{n-1}(m'H-mH'))'\le0$. Thus $m/H$ is nonincreasing
and $m(t)\le H(t)p(x)$.

Let $\ell=|y-x|\ge1$. By \eqref{local}, \eqref{logA} and $ |\nabla d|\le Cd $ ,
$|\nabla\log p|\le C$ and hence $p\ge cp(y)$ in $B_1(y)$. The part of
$\partial B_\ell(x)$ in this ball projects onto a set containing the
disk of radius $1/2$ in its tangent plane at $y$. Thus
\[
 c\ell^{1-n}p(y)\le m(\ell)\le H(\ell)p(x).
\]
Using $1-\cos\varphi\ge2\varphi^2/\pi^2$ with $ \theta_1=\cos\varphi $ for $0\le\varphi\le\pi$, we get
\[
 H(\ell)\le C e^{\sqrt2\ell}\int_0^\pi
   e^{-c\ell\varphi^2}\varphi^{n-2}\dd\varphi
 \le C e^{\sqrt2\ell}\ell^{-(n-1)/2}.
\]
This proves \eqref{prop}. For $\ell<1$ we use $|\nabla\log p|\le C$ directly.
\end{proof}

\subsection{The second fundamental form and its trace}
For a regular level let $\II$ denote its second fundamental form with the
convention $\II(\tau,\sigma)=D_\tau\nu\cdot\sigma$ for tangent vectors.
The estimates below apply at any value of $u$, arbitrarily close to
either of the phases.

\begin{proposition}\label{second}
For an entire solution of \eqref{AC}, at every regular point we have
\begin{equation}\label{curvature}
   R|\kappa|\le C d,\qquad R|\II|\le R| \nabla \nu|\le C\sqrt d .
\end{equation}
If $n=2$ we have also $|\nabla^2z|+R|\nabla \nu|\le C d$.
The same estimates hold at the center of the ball in Lemma~\ref{locallemma}.
\end{proposition}
\begin{proof}
Choose the last coordinate direction to be $\nu$ at the point. Differentiating
$\nu=\nabla z/R = \nabla z/| \nabla z|$ we obtain
\begin{equation}\label{Rgradv,Rk}
       R \nabla \nu=(I-\nu\otimes\nu) \nabla^2z,\qquad
       d_{x_i}=-2R z_{x_n x_i},\qquad R\kappa=\sum_{i<n}z_{x_i x_i}=-\sqrt2\,u d-z_{x_n x_n}.
\end{equation}
The bound for $ \nabla \nu$ is immediate from \eqref{local}. If $R\ge1/2$, by \eqref{Gradestp,d} we have
$|z_{x_n x_i}|\le|\nabla d|\le Cd$, giving the bound for $R\kappa$.
In dimension two the sum consists only of $z_{x_1 x_1}$, so every entry of
$\nabla^2z$ is bounded by $Cd$. If $R<1/2$, we have $d>3/4$ and
$\sqrt d\le 2d$, which proves the remaining assertions.
\end{proof}

\medskip
\noindent
\begin{remark}\label{QuantityB} Observe that the quantity $|B(u)|$ in Wang and Wei
\cite{WW2} is precisely $|D\nu|$. Indeed, differentiating
$\nabla u= |\nabla u| \nu$ and using $ \nabla_\nu\nu=\nabla_T\log |\nabla u|$, we obtain at regular points
\[
 |B(u)|^2=\frac{| \nabla^2u|^2-|\nabla |\nabla u||^2}{|\nabla u|^2}
 =| \nabla \nu|^2=|\II|^2+|\nabla_T\log |\nabla u||^2 .
\]
Here $\nabla_T$ is the tangential gradient.
Since $|\nabla u|^2=2W(u)R^2$, it follows from \eqref{curvature} that
\[
 |\nabla u|^2|B(u)|^2=2W(u)R^2| \nabla \nu|^2
 \le C\bigl(W(u)-\tfrac12|\nabla u|^2\bigr).
\]
Thus the curvature term in the stability inequality is controlled pointwise
by the difference in Modica's inequality, without assuming stability.
\end{remark}

For stable solutions in dimension $n\leq10$, Wang and Wei \cite[Theorem 1.1]{WW2} assuming that the gradient does not vanish and that $|B(u_\varepsilon)|$ is uniformly bounded in the transition region, establish interior H\"older estimates for the second fundamental form and a pointwise estimate for the mean curvature. Under
the hypotheses of Corollary \ref{cor:individual-levels} below, we establish the estimate for the mean curvature in $L^1$ on each level set for $ n \geq 2 $. Notice that the constant is uniform also with respect to the level set. 
In particular, we have the following estimate.
\begin{corollary}\label{cor:individual-levels}
Let $u=u_\varepsilon\colon B_2\subset\mathbb R^n\to(-1,1)$, $n\geq2$, be a
stable solution of $\varepsilon^2\Delta u=W'(u)$, where
$W(t)=(1-t^2)^2/4$. Suppose that
\[
  \frac{\varepsilon^2}{2}|\nabla u|^2\leq W(u)\quad\text{in }B_2,
  \qquad
  \int_{B_2}\left(\frac{\varepsilon}{2}|\nabla u|^2+
             \frac{W(u)}{\varepsilon}\right)dx\leq E_0
\]
and that, for some $0<b<1$ and $c_0>0$,
\[
  \varepsilon|\nabla u|\geq c_0
       \qquad\text{in }B_1\cap\{|u|\leq b\}.
\]
Then, for all sufficiently small $\varepsilon>0$ and every $s\in[-b,b]$,
\[
  \int_{\Sigma_s\cap B_1}
     \left(|\mathrm{II}|^2+\frac{|\kappa|}{\varepsilon}\right)
     \,d\mathcal H^{n-1}\leq C,
  \qquad \Sigma_s=\{u=s\},
\]
where $C$ depends only on $n,b,c_0$ and $E_0$.
\end{corollary}

\begin{proof} Set $z=\varepsilon h^{-1}(u) =\sqrt2\varepsilon\operatorname{arctanh}u $.
By Modica's inequality,
$0\leq R = | \nabla z|\leq1$, and the discrepancy is given by
\[
 D_\varepsilon:=\frac{W(u)}{\varepsilon}
        -\frac{\varepsilon}{2}|\nabla u|^2
       =\frac{W(u)}{\varepsilon}d_\varepsilon .
\]
Set $a=(1+b)/2$ and $V=B_{3/2}\cap\{|u|<a\}$. We use the quantitative
equipartition estimate of Liu et~al.~\cite[Proposition~2.6, (2.14)]{LLWWWW}.
In our notation its interior form reads
\[
  \int_V D_\varepsilon\,dx\leq C\varepsilon^2,
  \qquad\text{and}\qquad
  \int_V d_\varepsilon\,dx\leq C\varepsilon^3,
\]
since $W(u)\geq W(a)>0$ in $V$. 
Rescaling \eqref{stability} and taking a cutoff supported in $B_2$ and equal to one on $B_{3/2}$, we obtain
\[
  (1-a^2)^3\int_V d_\varepsilon\,dx
  \leq \int_{B_{3/2}} (1-u^2)^3d_\varepsilon\,dx
  \leq C\varepsilon^2\int_{B_2}(1-u^2)^2\,dx
  \leq C E_0\varepsilon^3.
\]
For the second inequality, we take $ \phi=(1-u^2) \eta $ in \eqref{stability} and integrating by parts
\begin{align*}
\int_{B_2} (1-u^2)[ \varepsilon^2 \Delta(1-u^2) -(3u^2-1)(1-u^2)] \eta^2 dx \leq \varepsilon^2 \int_{B_2} (1-u^2)^2 | \nabla \eta|^2 dx
\end{align*}
so, by the identity $ \varepsilon^2 \Delta(1-u^2) = (3u^2 -1)(1-u^2) +(1-u^2)^2 d_{\varepsilon} $ we have
$$ \int_{B_2} (1-u^2)^3d_\varepsilon \eta^2 \,dx
  \leq \varepsilon^2\int_{B_2}(1-u^2)^2 | \nabla \eta|^2 \,dx $$

To pass from the transition region to a prescribed level set, we compute a
flux. Take nonnegative cutoffs $\eta\in C_c^1(B_{3/2})$ and
$\chi\in C_c^1((-a,a))$, equal to one on $B_1$ and $[-b,b]$,
respectively, and set
\[
                       X=\eta\,\chi(u)\,d_\varepsilon\,\nabla z .
\]
By Lemma~\ref{locallemma} applied at scale $\varepsilon$,
$\varepsilon|\nabla d_\varepsilon|\leq Cd_\varepsilon$ in $B_{3/2}$.
Since $\varepsilon\Delta z=-\sqrt2\,u d_\varepsilon$ and
$\varepsilon|\nabla u|\leq1/\sqrt2$, we have
\[
  |\operatorname{div}X|\leq C\bigl(|\nabla d_\varepsilon|
            +\varepsilon^{-1}d_\varepsilon\bigr)
       \leq C\varepsilon^{-1}d_\varepsilon
       \qquad\text{in }V.
\]

Suppose first that $s\in(-b,b)$ is a regular value of $u$ in $B_{3/2}$.
The outer normal to $\{u<s\}$ is $\nabla z/R$, and
$R=\varepsilon|\nabla u|/\sqrt{2W(u)}\geq\sqrt2\,c_0$ on
$\Sigma_s\cap B_1$. Hence the divergence theorem gives
\[
 \sqrt2\,c_0\int_{\Sigma_s\cap B_1}d_\varepsilon\, d\mathcal H^{n-1}
 \leq \int_{\Sigma_s\cap B_{3/2}}\eta R d_\varepsilon\, d\mathcal H^{n-1}
 =\int_{\{u<s\}}\operatorname{div}X\,dx
 \leq\frac C\varepsilon\int_V d_\varepsilon\,dx
 \leq C\varepsilon^2 ,
\]
since $ X \cdot \nu = \eta d_{\varepsilon} R $ on $ \Sigma_s $. 
Note that the lower bound in $ R $ holds only in $ B_1 $ by assumption, so we need also the following. By Sard's theorem we may approach any $s\in[-b,b]$ by such values. Since $\nabla u$ does not vanish on $\Sigma_s\cap B_1$, the implicit function theorem gives smooth local convergence of the level sets there. Passing to the limit with compactly supported cutoffs and then approximating \(B_1\) from inside by an increasing sequence of smaller balls $ B_\rho $ and letting $ \rho \rightarrow 1 $, by the monotone convergence theorem, we obtain the estimate for every $s$.

Finally, by Proposition~\ref{second} at scale $\varepsilon$,
\[
 \varepsilon^2 R^2|\mathrm{II}|^2
 \leq\varepsilon^2 R^2|D\nu|^2\leq Cd_\varepsilon,
 \qquad \varepsilon R|\kappa|\leq Cd_\varepsilon .
\]
Integrating over $\Sigma_s\cap B_1$ and using again $R\geq\sqrt2\,c_0$
proves the assertion.
\end{proof}

\begin{remark}[An integral analogue of the Wang--Wei estimates]\label{RmkWWest}
Since $|B(u)|=|D\nu|$, we have proved that, uniformly for $|s|\leq b$,
\[
 \|B(u)\|_{L^2(\Sigma_s\cap B_1)}\leq C,\qquad
 \|\kappa\|_{L^1(\Sigma_s\cap B_1)}\leq C\varepsilon .
\]
For stable solutions in dimensions $n\leq10$, Wang and
Wei~\cite[Theorem~1.1]{WW2} assume that the gradient does not vanish
and that $|B(u)|$ is uniformly bounded in the transition region.
They obtain interior $C^\theta$ estimates for the second fundamental
forms and the pointwise bound $|\kappa|\leq C\varepsilon$.
Under the hypotheses of the corollary the same orders in $\varepsilon$
hold in $L^2$ and $L^1$, respectively, in every dimension.
The coarea formula alone would give an average over $s$.
The flux through $\{u=s\}$ gives the estimate on each level separately.
\end{remark}

\subsection{Application: Stationarity of the associated varifold}

In their classical work, Hutchinson and Tonegawa \cite[Theorem~1]{HT} established the stationarity
of the limiting varifold associated with the Allen--Cahn equation (see also \cite[Chapter~1]{BethuelBook}).

It is interesting to observe that, under the assumptions
of Corollary \ref{cor:individual-levels}, the curvature estimates obtained above
allow us to recover stationarity directly at the level
of each individual hypersurface, with a quantitative
estimate on its first variation.

\begin{corollary}
\label{cor:stationarity-levels}
Under the hypotheses of Corollary~\ref{cor:individual-levels}, let $V_{\varepsilon,s}=|\Sigma_{\varepsilon,s}|$
denote the varifold associated with the hypersurface $\Sigma_{\varepsilon,s}=B_1\cap\{u_\varepsilon=s\}$.
For all sufficiently small $\varepsilon>0$ and every $s\in[-b,b]$ we have
\[
  \mathcal H^{n-1}( \Sigma_{\varepsilon,s})\leq C,\qquad
  |\delta V_{\varepsilon,s}(X)|\leq C\varepsilon\|X\|_{L^\infty(B_1)}
  \quad\text{for all } X\in C_c^1(B_1;\mathbb R^n),
\]
where $C$ depends only on $n,b,c_0$ and $E_0$.

Moreover, for every sequence $\varepsilon_j\downarrow0$ there are a subsequence
$\varepsilon_{j_k}$ and a stationary integral $(n-1)$-varifold $V$ in $B_1$
such that
\[
       V_{\varepsilon_{j_k},s_k}\rightharpoonup V
       \qquad\text{for every choice of }s_k\in[-b,b].
\]
In particular, the subsequence is independent of the choice of levels.
\end{corollary}

\begin{proof}
Write $\Sigma_s=\Sigma_{\varepsilon,s}$, $\nu=\nabla u/|\nabla u|$,
$\kappa=\operatorname{div}\nu$ and for every $ \Phi : B_1 \times G(n,n-1) \rightarrow \mathbb{R} $ continuous and compactly supported function, we define $$ V_{\varepsilon,s} ( \Phi) = \int_{\Sigma_s} \Phi(x, T_x \Sigma_s) d \mathcal{H}^{n-1} , $$ where $ \mathscr{G} = G(n,n-1) $ denotes the Grassmannian of unoriented $ (n-1)- $dimensional linear subspaces of $ \mathbb{R}^n $.
By corollary \ref{cor:individual-levels} and remark \ref{RmkWWest},
\begin{equation}\label{CorPfCurvBound}
\int_{\Sigma_s}|\kappa|\, d \mathcal{H}^{n-1} \leq C\varepsilon,\qquad
   \int_{\Sigma_s}|D\nu|^2\, d \mathcal{H}^{n-1} \leq C
       \qquad(-b\leq s\leq b).
\end{equation}
Decompose $X=X^\top+(X\cdot\nu)\nu$. By compact support,
$\int_{\Sigma_s}\operatorname{div}_{\Sigma_s}X^\top\,dS=0$.
Thus only the normal component contributes to the first variation of area, and
\begin{equation}\label{CorPfVarBound}
\delta V_{\varepsilon,s}(X)
     =\int_{\Sigma_s}\operatorname{div}_{\Sigma_s}X\, d \mathcal{H}^{n-1}
     =\int_{\Sigma_s}\kappa\,X\cdot\nu\, d \mathcal{H}^{n-1},
  \qquad
  |\delta V_{\varepsilon,s}(X)|\leq C\varepsilon\|X\|_\infty .
\end{equation}
Note that by the first equation above can be seen that the stationary varifolds generalize the notion of minimal surfaces. The bound in the variation of the varifold above is obtained by Corollary \ref{cor:individual-levels}.

To estimate the area, take $0\leq\eta\leq1$ in $C_c^1(B_1)$ and set
$A_\eta(s)=\int_{\Sigma_s}\eta\, d \mathcal{H}^{n-1} $. By the coarea formula and the energy bound,
\[
 \sqrt{2W(b)}\int_{-b}^{b}A_\eta( \tau )\,d \tau
 \leq\int_{B_1}\sqrt{2W(u)}\,|\nabla u|\,dx\leq E_0 .
\]
To pass from this average to a prescribed level set, we compare two fluxes.
For $-b\leq s<t\leq b$, the outer normals to $U_{s,t}=B_1\cap\{s<u<t\}$
on $\Sigma_t$ and $\Sigma_s$ are $\nu$ and $-\nu$, respectively.
Applying the divergence theorem to $\eta\nu$ gives
 \begin{equation*}
 \begin{gathered}
 |A_\eta(t)-A_\eta(s)| = \left| \int_{U_{s,t}} \Div ( \eta \nu) dx \right|
 =\left|\int_{U_{s,t}}(\nabla\eta\cdot\nu+\eta\kappa)\,dx\right|  \\
  \leq \|\nabla\eta\|_{L^1(B_1)}
       +\frac{\varepsilon}{c_0}\int_s^t\int_{\Sigma_{\tau}}|\kappa|\, d \mathcal{H}^{n-1}\,d \tau
 \leq \|\nabla\eta\|_{L^1(B_1)}+C\varepsilon^2(t-s),
 \end{gathered}
 \end{equation*}
where we used coarea formula and $\varepsilon|\nabla u|\geq c_0$ for the last inequality.
Choose $\eta=1$ on $B_{1-\rho}$ with $|\nabla\eta|\leq C/\rho$.
Since the annulus $ B_1 \setminus B_{1-\rho} $ has volume at most $C\rho$, we have $\|\nabla\eta\|_{L^1}\leq C$.
Comparing $A_\eta(s)$ with its average gives $A_\eta(s)\leq (2b)^{-1}\int_{-b}^b A_\eta(r)\,dr+C\leq C$.
Letting $\rho\downarrow0$ proves the area bound since $ \mathcal{H}^{n-1} ( \Sigma_s \cap B_{1- \rho} ) \leq A_{\eta} (s) $.

We now compare the tangent planes as well. Identify each plane in
$ \mathscr{G}=G(n,n-1)$ with its orthogonal projection and set $P:=I-\nu\otimes\nu$.
For $\Phi\in C_c^1(B_1\times G)$ we have
$V_{\varepsilon,s}(\Phi)=\int_{\Sigma_s}\Phi(x,P(x))\, d \mathcal{H}^{n-1} $.
Define $Y(x):=\Phi(x,P(x))\nu(x)$, so that the flux of $ Y $ through $ \Sigma_s $ equal to the action of the varifold on the test function $ \Phi $. Since $|DP|\leq2|D\nu|$, the chain rule gives
$|\operatorname{div}Y|\leq C\|\Phi\|_{C^1}(1+|D\nu|)$.
The same flux argument and coarea yield
 \begin{equation}\label{CorPfVarDiffrnc}
 \begin{gathered}
 |V_{\varepsilon,t}(\Phi)-V_{\varepsilon,s}(\Phi)|
 =\left|\int_{U_{s,t}}\operatorname{div}Y\,dx\right|\\
 \leq C\varepsilon\|\Phi\|_{C^1}
       \int_s^t\int_{\Sigma_{\tau}}(1+|D\nu|)\, d \mathcal{H}^{n-1} \,d \tau
 \leq C\varepsilon(t-s)\|\Phi\|_{C^1}.
 \end{gathered}
 \end{equation}
Here we used Cauchy--Schwarz, the lower bound on $ | \nabla u| $ and the bounds on the area and \eqref{CorPfCurvBound}.

By Allard's compactness theorem~\cite[\S6]{Allard72}, the area and first
variation bounds give a subsequence $V_{\varepsilon_{j_k},0}$ converging
to an integral varifold $V$ in $B_1$. Since $(x,P)\mapsto\operatorname{tr}(P\,DX(x))$
is continuous with compact support, varifold convergence gives
 $\delta V(X) = \int_{B_1 \times \mathscr{G}} \operatorname{tr}(P\,DX(x)) dV(x,P) =\lim_k\delta V_{\varepsilon_{j_k},0}(X)=0$ by \eqref{CorPfVarBound}. Therefore $ V $ is stationary.
Finally, the same subsequence works for all level sets since the estimate \eqref{CorPfVarDiffrnc} is uniform in $ s $ and $ t $, for every $\Phi\in C_c^1(B_1\times G)$. So,
$$ |V_{\varepsilon_{j_k}, s_k} ( \Phi) - V( \Phi) | \leq | V_{\varepsilon_{j_k}, s_k} ( \Phi) - V_{\varepsilon_{j_k},0} ( \Phi) | + | V_{\varepsilon_{j_k},0} ( \Phi) - V( \Phi) | $$
and both terms converge to zero. 
The uniform area bound, by a simple approximation argument, extends this convergence by density to all $\Phi\in C_c(B_1\times \mathscr{G})$.
\end{proof}

\begin{remark}\label{Rmkvarifold}
The varifold of Hutchinson and Tonegawa~\cite[\S\S2.1--2.2]{HT}
is obtained by averaging over all the levels of $u_\varepsilon$.
In their normalization, with $f=\sqrt{2W}$, we have
\[
  2V_\varepsilon^{\mathrm{HT}}
  =\int_{-1}^{1} f(t)V_{\varepsilon,t}\,dt,
  \qquad
  c_W=\int_{-1}^{1} f(t)\,dt=\frac{2\sqrt{2}}{3}.
\]
Under the hypotheses of Corollary~\ref{cor:individual-levels},
we can compare this average with any single level in $[-b,b]$.
Indeed, applying the flux argument on both sides of $\{u_\varepsilon=s\}$,
we obtain, for every $\Phi\in C_c^1(B_1\times G(n,n-1))$,
\begin{equation}\label{eq:diffuse-level}
  \sup_{|s|\leq b}
  \left|\frac{2}{c_W}V_\varepsilon^{\mathrm{HT}}(\Phi)
                 -V_{\varepsilon,s}(\Phi)\right|
  \leq C\varepsilon\|\Phi\|_{C^1},
\end{equation}
where $C$ depends only on $n,b,c_0$ and $E_0$.
Taking $s=0$ and using asymptotic equipartition, we obtain along
the subsequence of Corollary~\ref{cor:stationarity-levels}
\[
  \frac{2}{c_W}V_\varepsilon^{\mathrm{HT}}\rightharpoonup V,
  \qquad
  \frac{1}{c_W}\left(\frac{\varepsilon}{2}|\nabla u_\varepsilon|^2
       +\frac{W(u_\varepsilon)}{\varepsilon}\right)dx
  \rightharpoonup\|V\| \quad\text{in } B_1.
\]
Thus the diffuse interface and each prescribed level have the same
stationary integral limit, with the same multiplicity. For further details we refer to the Appendix \ref{Appendix}.
\end{remark}

\subsection{A comparison without density}
The following is an application of the calibration argument in Section~\ref{cal}.
The lower bound for $R$ will be required only on the surface being compared.
The competitor can pass through critical points of $u$.

\begin{theorem}\label{ordinary}
Suppose that $u$ is an entire solution, $V\Subset\R^n$ is open, $s$ is a
regular value near $\overline V$ and $R\ge b>0$ on $\Sigma_s\cap V$,
where $b\le1$. For a set $F$ of locally finite perimeter with $F\sm E_s\Subset V$, set
$X_b=\nabla z/\max\{R,b\}$. Then
\begin{align}
 \PP (E_s,V)+\frac12\int_{\partial^*F\cap V}|\nu_F-X_b|^2\ds
           \le \PP (F,V)+\frac Cb\int_{F\sm E_s}d(x)\dd x .
 \label{almostper}
\end{align}
\end{theorem}
\begin{proof}
The locally Lipschitz field $X_b$ has length at most one and agrees with
$\nu_{E_s}$ on $\Sigma_s\cap V$. On $\{R>b\}$ its divergence is $\kappa$.
On $\{R<b\}$ its divergence is $-\sqrt2\,u d/b$. The same last expression
holds almost everywhere on $\{R=b\}$, since $\nabla R=0$ almost everywhere
on this set. Hence $|\Div X_b|\le Cd/b$ by \eqref{curvature}. Finally,
\[
      1-X_b\cdot\nu_F
       =\tfrac12|\nu_F-X_b|^2+\tfrac12(1-|X_b|^2).
\]
Apply \eqref{basic} with $g=1$.
\end{proof}
\begin{remark}\label{RmkPerimeter}
It is natural to ask how the ordinary perimeter of $ E_s $ can decrease under a compact perturbation. 
Theorem \ref{ordinary} gives a quantitative answer in terms of the difference
in Modica's inequality. Indeed, if $d\leq\delta$ in the region of
the variation $F\triangle E_s$, then
\[
 \PP (E_s,V)\leq \PP (F,V)
       +\frac{C\delta}{b}|F\triangle E_s|.
\]
Thus, the closer we are to equality in Modica's inequality, the
closer the level sets are to minimizing perimeter.
\end{remark}

For instance, if $u$ is stable and $F\sm E_s\subset B_\rho\cap\{|u|\le1-\eps\}$
with $0<\eps<1$, the error in the right hand side of \eqref{almostper} is bounded by
\begin{equation}\label{stabper}
               \frac{C}{b\eps^3\rho^2}\,\EE(u,B_{2\rho}).
\end{equation}
Indeed, in the region of the variation $1-u^2\ge\eps$, we have $ \varepsilon^3 \int_{F\sm E_s} d \: dx \leq \int_{B_\rho} (1-u^2)^3 d \: dx $ and using in \eqref{stability} a cutoff equal to one on $B_\rho$, vanishing
outside $B_{2\rho}$, with gradient bounded by $C/\rho$ we have $ \varepsilon^3 \int_{F\sm E_s} d \: dx \leq \frac{1}{ \rho^2}\,\EE(u,B_{2\rho}) $, recalling also that $(1-u^2)^2=4W(u)$.

\subsection{Sharpness of the local curvature estimates}
The difference between the two powers of $d$ in \eqref{curvature} is due to the possible cancellation of the principal curvatures. The following proposition illustrates that the power of $ d $ in Proposition \ref{second} is sharp. We use the notation that the quantities $ A \;,\: B $ satisfy $ A \asymp B $, if there exist two positive constants $ c_1 \;,\: c_2 $ such that $ c_1 A \leq B \leq c_2 A $.

\begin{proposition}\label{examples}
There exists a family of solutions $ u_t=h(z_t) $ of \eqref{AC} in $B_4$, obtained by $ z_0 =x_n $ satisfying $1/2\le R\le1$ and $d_t(0)>0$ with $ d_t(0) \asymp t $, such that $|\kappa_t(0)|\ge c d_t(0)$. For $n\ge3$
there is a second family with $ d_t(0) \asymp t^2 $ and $|\II_t(0)|\ge c\sqrt{d_t(0)}$.
\end{proposition}

\begin{proof}
We perturb the solution $z_0=z=x_n$ of $\Delta z=a(z)(1-|\nabla z|^2)$,
$a(z)=-\sqrt2\,h(z)$. The linearization of
$\mathscr L(z)=\Delta z-a(z)(1-|\nabla z|^2)$ at $x_n$ is
\[
                \mathcal A\psi=\Delta\psi+2a(x_n) \psi_{x_n} .
\]
with perturbation $ z_t = x_n + t \phi + O(t^2) $. Let $0<\beta<1$, by regularity theory \cite{GT},
$\mathcal A$ is an isomorphism from the space of $C^{2,\beta}(\overline B_4)$
functions vanishing on $\partial B_4$ onto $C^{0,\beta}(\overline B_4)$.
Applying the implicit function theorem to $ \mathscr L ( x_n + t \phi +w_t )=0$,
$w_t|_{\partial B_4}=0$, gives smooth dependence on the perturbation $\phi$.
The expansions below are in $C^{2,\beta}(\overline B_4)$.

Choose functions of one variable $w_0,v_0$ satisfying
\[
 w_0''+2a w_0'=0,\quad w_0(0)=0,\quad w_0'(0)=1,\qquad
 v_0''+2a v_0'=-1,\quad v_0(0)=v_0'(0)=0 .
\]
In particular $w_0'(s)=\exp(-2\int_0^s a(\tau)\dd\tau)>0$.
Then $\psi=x_1^2/2+v_0(x_n)-K w_0(x_n)$ satisfies $\mathcal A\psi=0$.
Choose $K$ so large that $ \psi_{x_n} \le-1$ on $\overline B_4$.
With boundary values $x_n+t\psi$ we obtain
$z_t=x_n+t\psi+O(t^2)$. Consequently
\[
       d_t=-2t \psi_{x_n} +O(t^2),\qquad \kappa_t(0)=t+O(t^2).
\]
To see the last equality, observe that the tangent plane at the origin differs from $e_n^\perp$ by $O(t)$. Since the Hessian of the unperturbed solution vanishes, taking the tangential trace
of $D^2z_t$ in \eqref{Rgradv,Rk} gives
$ R_t(0)\kappa_t(0)
 =t\sum_{i=1}^{n-1}\psi_{x_ix_i}(0)+O(t^2). $
The assertion now follows from $R_t(0)=1+O(t)$. In particular, since $d_t(0)=2Kt+O(t^2)$, we obtain
$ |\kappa_t(0)|\geq\frac{t}{2}\geq c\,d_t(0)$ for all sufficiently small $t>0$. 
This proves the first assertion for small $t>0$.

For the second assertion take $Q=(x_1^2-x_2^2)/2$. Here $n\ge3$ is needed
to have two tangential directions. With boundary data $x_n+tQ-Kt^2 w_0(x_n)$, set
\[
               z_t=x_n+tQ+t^2( \tilde{v}-Kw_0(x_n))+o(t^2),
\]
where $ \tilde{v} $ is independent of $K$. 
We have $ 0= \mathscr{L} (z_t) $ and $ \mathscr{L}(x_n) =0 \;,\: \mathscr{L}'(x_n) = \mathcal{A} \;,\: Q_{x_n}=0 $ and $ \mathcal{A} Q =0 $. Therefore, $ \mathcal{A} ( \tilde{v}) = \mathcal{A} ( \tilde{v} -Kw_0) = -\mathscr{L} ''(x_n)[Q,Q]/2 = - a(x_n)| \nabla Q|^2 $.
Take $ \tilde{v} $ to be the solution of $ \mathcal{A} ( \tilde{v}) = - a(x_n)| \nabla Q|^2$ in $ B_4 $ and zero boundary values. Thus
\[
              \frac{d_t}{t^2}=2K w_0'-2 \tilde{v}_{x_n}-|\nabla Q|^2+o(1).
\]
Fix $K$ large enough to make the sum of the first three terms in the right hand side above is at least one
on $\overline B_4$. Then $ct^2\le d_t\le Ct^2$, whereas
$\II_t(0)/t$ tends, in a continuous tangent frame, to the restriction of
$ \nabla^2 Q$ to $e_n^\perp$, which has eigenvalues $1$ and $-1$ in the first
two directions, so $ \dfrac{| \II_t(0) |}{t} \rightarrow \sqrt{2} $ as $ t \rightarrow 0 $. In both constructions $u_t=h(z_t)$ solves \eqref{AC} by \eqref{trans}, and $1/2\le|\nabla z_t|\le1$ for small $t>0$.
\end{proof}

\section{Proof of Theorem \ref{radii}}\label{graph}

We now prove Theorem~\ref{radii}. For the separation of the sheets of the
zero level set see \cite{LL,LZ,WW2}. Here the level set is arbitrary and
we assume neither stability nor an energy bound.
\subsection{Proof of (i)}
We may assume that $x_0=0$, so that $d(0)=\delta $. Set
\[
L = \log( 1 / \delta) , \qquad
  \alpha=\frac{n-1}{2},\qquad
  r=\frac{1}{2\sqrt2}\bigl(L-(\alpha+4)\log L\bigr).
\]
With this choice of $r$ we have $r\sim L/(2\sqrt2)$ as
$\delta\downarrow0$ and $L^\alpha e^{2\sqrt2\,r-L}=L^{-4}$.

Let us first observe that in estimating $d(x)$ we may use the value of
$d$ at the origin and that of $A$ at any point $y$ of the level set
through the origin. Indeed, if $u(y)=u(0)$ then $A(0)=A(y)$. Thus,
by \eqref{prop} and \eqref{logA}, for every $x\in\R^n$ we have
\begin{equation}\label{twoends}
\begin{aligned}
  d(x)&\le C(1+|x|)^\alpha e^{\sqrt2\,|x|-L}
                    \frac{A(y)}{A(x)}\\
      &\le C(1+|x|)^\alpha
              \exp\bigl(\sqrt2\,(|x|+|x-y|)-L\bigr).
\end{aligned}
\end{equation}
For $y=0$ the sum of the two distances in \eqref{twoends} reduces to
$2|x|$. Hence for $x\in B_r$ we obtain
\[
  d(x)\le C(1+r)^\alpha e^{2\sqrt2\,r-L}\le C L^{-4}.
\]
Consequently, by \eqref{local}, $|\nabla^2 z|\le C L^{-2}$ in $B_r$.
Since $\nabla z(0)=\sqrt{1-\delta}\,e$ (recall that $ e = \frac{\nabla z(0)}{| \nabla z(0)|} $), integration along the segment
joining $0$ to $x$ gives
\begin{equation}\label{fullball}
  |\nabla z(x)-e|
  \le 1-\sqrt{1-\delta}
      +|x|\int_0^1|\nabla^2 z(tx)|\,\mathrm{d}t
  \le \delta+\frac{C|x|}{L^2}\le\frac{C}{L}.
\end{equation}
In particular, $\partial_e u=\sqrt{2W(u)}\,\partial_e z>0$ in $B_r$
for $L$ sufficiently large. This proves (i).

\subsection{Proof of (ii)}
Let $\Gamma=\{u=u(0)\}\cap B_{2r}$ and fix $y\in\Gamma$.
For $x\in[0,y]$ we now have
\[
                     |x|+|x-y|=|y|<2r.
\]
Thus, by \eqref{twoends}, the estimate $d(x)\le C L^{-4}$ holds
on the whole segment. Arguing as in \eqref{fullball}, we obtain
\begin{equation}\label{chord}
  \sup_{0\le t\le1}|\nabla z(ty)-e|\le\frac{C}{L}
  \qquad\text{for every }y\in\Gamma.
\end{equation}

It follows that $\partial_e z>0$ on $\Gamma$. Hence, on any line
parallel to $e$, the function $z-z(0)$ changes sign from negative
to positive at each of its zeros in $B_{2r}$. There can be at most
one such zero, since between two consecutive zeros the sign is constant.
By the implicit function theorem, $\Gamma$ is therefore a smooth graph
over an open subset of $e^\perp$.

We claim that $\Gamma$ is connected. Otherwise, let $S$ be a component
which does not contain the origin and let $y\in S$ be a point nearest
to the origin, $ y = \min_{x \in S} |x| $. Such a point exists since $S$ is relatively closed in
$B_{2r}$ and $S\cap\overline B_{|s_0|}$ is compact for any $s_0 \in S$.
Since $|x|^2$ attains its minimum on $S$ at $y$, the vector $y$ is
normal to $S$ and hence parallel to $\nabla z(y)$. On the other hand,
$z(y)=z(0)$ and thus $y\cdot\nabla z(ty)=0$ for some
$t\in(0,1)$. Therefore $\nabla z(ty)$ is orthogonal to $\nabla z(y)$ and
\eqref{chord} gives
\[
  1-\frac{C}{L}\le|\nabla z(y)|
  \le|\nabla z(y)-\nabla z(ty)|\le\frac{2C}{L},
\]
a contradiction for $L$ sufficiently large. This proves (ii).

\begin{remark}\label{MultipleSheets}
The conclusion of Theorem \ref{radii} allows the occurrence of multiple sheets (see the works of Wang and Wei \cite{WW1,WW2}). Indeed, while a fixed neighborhood may contain \(Q\) distinct sheets converging to the same limiting hypersurface, Theorem \ref{radii} determines, in terms of the discrepancy at a single point, a scale within which only one sheet passing through that point is contained in the ball $ B_{2r}(x_0) $.

This distinction is already apparent in the periodic solutions of Subsection 6.3. In fact, for 
\(u_\varepsilon(x)=v_\lambda(x_n/\varepsilon)\) we have $ \{u_\varepsilon=0\}
=\bigcup_{k\in\mathbb Z}\{x_n=2k\varepsilon T_\lambda\} $ and the distance between two consecutive sheets satisfies
\[
2\varepsilon T_\lambda
\sim\frac{\varepsilon}{\sqrt2}\log\frac1{\delta_\lambda},
\qquad \delta_\lambda=(1-\lambda^2)^2,
\quad\text{as }\lambda\uparrow1.
\]
Thus, although the zero level consists of infinitely many parallel hyperplanes, only one of them intersects \(B_{2\varepsilon T_\lambda}(0)\), illustrating also the optimality of the radius in Theorem \ref{radii}.
\end{remark}

\subsection{Optimality of the constant}
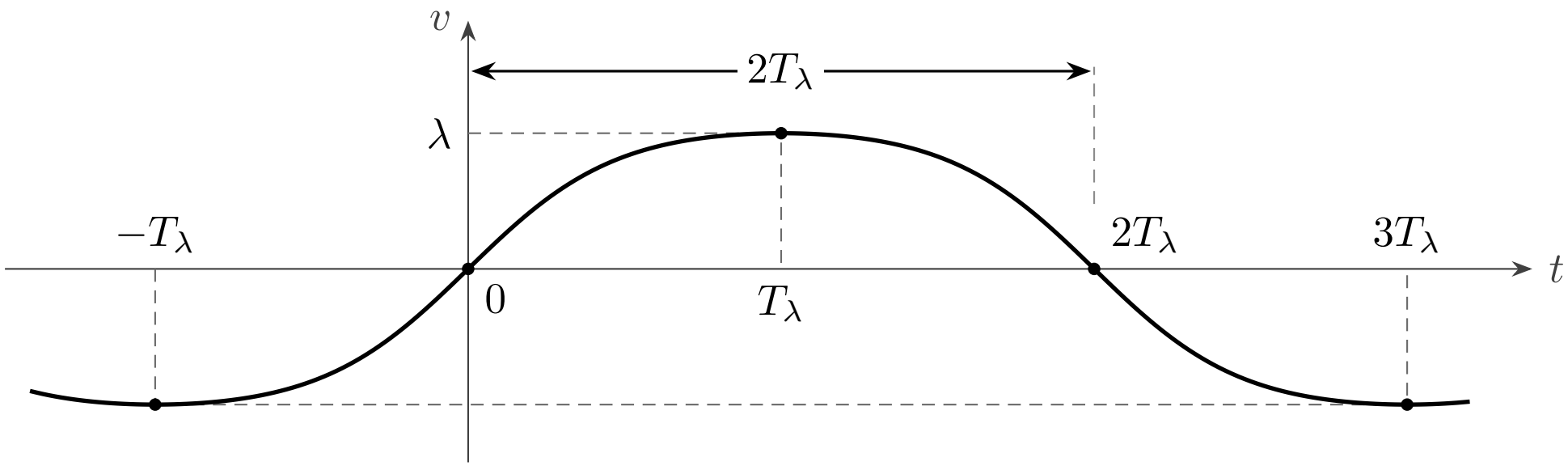
\begin{figure}[ht]
\centering
\begin{tikzpicture}[x=2.56cm,y=1.18cm,>=Stealth,font=\small]
\draw[->,black!75] (-1.48,0) -- (3.4,0) node[right]{$t$};
\draw[->,black!75] (0,-1.34) -- (0,1.72) node[left]{$v$};
\draw[densely dashed,black!58] (0,.94) node[left,black]{$\lambda$}
 -- (1,.94) -- (1,0);
\draw[densely dashed,black!58] (-1,0) -- (-1,-.94)
 -- (3,-.94) -- (3,0);
\draw[line width=1pt] plot[smooth] coordinates {
(-1.40,-0.845687) (-1.36,-0.866043) (-1.32,-0.883288) (-1.28,-0.897742) (-1.24,-0.909691)
(-1.20,-0.919385) (-1.16,-0.927032) (-1.12,-0.932804) (-1.08,-0.936833) (-1.04,-0.939213)
(-1.00,-0.940000) (-0.96,-0.939213) (-0.92,-0.936833) (-0.88,-0.932804) (-0.84,-0.927032)
(-0.80,-0.919385) (-0.76,-0.909691) (-0.72,-0.897742) (-0.68,-0.883288) (-0.64,-0.866043)
(-0.60,-0.845687) (-0.56,-0.821871) (-0.52,-0.794223) (-0.48,-0.762365) (-0.44,-0.725925)
(-0.40,-0.684558) (-0.36,-0.637975) (-0.32,-0.585969) (-0.28,-0.528450) (-0.24,-0.465476)
(-0.20,-0.397284) (-0.16,-0.324303) (-0.12,-0.247173) (-0.08,-0.166724) (-0.04,-0.083958)
(0.00,0.000000) (0.04,0.083958) (0.08,0.166724) (0.12,0.247173) (0.16,0.324303)
(0.20,0.397284) (0.24,0.465476) (0.28,0.528450) (0.32,0.585969) (0.36,0.637975)
(0.40,0.684558) (0.44,0.725925) (0.48,0.762365) (0.52,0.794223) (0.56,0.821871)
(0.60,0.845687) (0.64,0.866043) (0.68,0.883288) (0.72,0.897742) (0.76,0.909691)
(0.80,0.919385) (0.84,0.927032) (0.88,0.932804) (0.92,0.936833) (0.96,0.939213)
(1.00,0.940000) (1.04,0.939213) (1.08,0.936833) (1.12,0.932804) (1.16,0.927032)
(1.20,0.919385) (1.24,0.909691) (1.28,0.897742) (1.32,0.883288) (1.36,0.866043)
(1.40,0.845687) (1.44,0.821871) (1.48,0.794223) (1.52,0.762365) (1.56,0.725925)
(1.60,0.684558) (1.64,0.637975) (1.68,0.585969) (1.72,0.528450) (1.76,0.465476)
(1.80,0.397284) (1.84,0.324303) (1.88,0.247173) (1.92,0.166724) (1.96,0.083958)
(2.00,0.000000) (2.04,-0.083958) (2.08,-0.166724) (2.12,-0.247173) (2.16,-0.324303)
(2.20,-0.397284) (2.24,-0.465476) (2.28,-0.528450) (2.32,-0.585969) (2.36,-0.637975)
(2.40,-0.684558) (2.44,-0.725925) (2.48,-0.762365) (2.52,-0.794223) (2.56,-0.821871)
(2.60,-0.845687) (2.64,-0.866043) (2.68,-0.883288) (2.72,-0.897742) (2.76,-0.909691)
(2.80,-0.919385) (2.84,-0.927032) (2.88,-0.932804) (2.92,-0.936833) (2.96,-0.939213)
(3.00,-0.940000) (3.04,-0.939213) (3.08,-0.936833) (3.12,-0.932804) (3.16,-0.927032)
(3.20,-0.919385)
};
\foreach \x/\y in {-1/-.94,0/0,1/.94,2/0,3/-.94}
  \fill (\x,\y) circle [radius=1.45pt];
\node[below right] at (0,0){$0$};
\node[above] at (-1,0){$-T_\lambda$};
\node[below] at (1,0){$T_\lambda$};
\node[above right] at (2,0){$2T_\lambda$};
\node[above] at (3,0){$3T_\lambda$};
\draw[densely dashed,black!45] (2,.45) -- (2,1.4);
\draw[<->,semithick] (.01,1.37)--(1.99,1.37) node[midway,fill=white,inner sep=2pt]{$2T_\lambda$};
\end{tikzpicture}
\caption{The first positive critical point $T_\lambda$ and the first positive zero $2T_\lambda$.}
\label{periodic}
\end{figure}

Let $0<\lambda<1$ and consider the solution of
\[
  v''=v^3-v,\qquad v(0)=0,\qquad
  v'(0)=\sqrt{2\bigl(W(0)-W(\lambda)\bigr)}.
\]
Multiplying by $v'$ and integrating, we obtain
$\tfrac12(v')^2=W(v)-W(\lambda)$. Thus $v$ increases until it reaches
its first maximum $\lambda$ at
\begin{equation}\label{turn}
  T_\lambda=\sqrt2\int_0^\lambda
       \frac{\mathrm{d}s}{\sqrt{(1-s^2)^2-(1-\lambda^2)^2}}.
\end{equation}
The integral is finite since $W'(\lambda)<0$. By uniqueness, $v$ is
odd about $0$ and even about $T_\lambda$. It follows that $v$ extends
to a $4T_\lambda$-periodic solution and its first positive zero is
$2T_\lambda$ (see Figure~\ref{periodic}).

Taking $u(x)=v(x_n)$ we have $e=e_n$, $u(0)=0$ and
$\delta=W(\lambda)/W(0)=(1-\lambda^2)^2$.
Observe that replacing $\mathrm{d}s$ by $s\,\mathrm{d}s$ in \eqref{turn}
introduces a bounded error. Indeed, since
$2-\lambda^2-s^2\ge(1-s)^2$ for $0\le s\le\lambda$, we have
\[
  0\le\int_0^\lambda
  \frac{(1-s)\,\mathrm{d}s}
       {\sqrt{(\lambda^2-s^2)(2-\lambda^2-s^2)}}
  \le\int_0^\lambda\frac{\mathrm{d}s}{\sqrt{\lambda^2-s^2}}
  =\frac{\pi}{2}.
\]
The change of variable $t=1-s^2$ now gives, as $\lambda\uparrow1$,
\[
  T_\lambda
  =\frac1{\sqrt2}\int_{\sqrt\delta}^1
                   \frac{\mathrm{d}t}{\sqrt{t^2-\delta}}+O(1)
  =\frac1{\sqrt2}\log\frac{1+\sqrt{1-\delta}}{\sqrt\delta}+O(1)
  =\frac{L}{2\sqrt2}+O(1).
\]

Since $v''(T_\lambda)=\lambda^3-\lambda<0$, $v'$ changes sign at
$T_\lambda$. Thus $u$ fails to be increasing in the direction $e_n$
in $B_{\rho}$ if $ \rho >T_\lambda$. If $\rho >2T_\lambda$, the two points $0$ and
$2T_\lambda e_n$ of the zero level set lie in $B_{\rho}$ on the same line parallel
to $e_n$. This proves the optimality of the constant.\qed

$ \\ $

\appendix

\section{The stationarity of the limiting varifold related to \cite{HT}}\label{Appendix}

\noindent\textit{Setting.}
  Let $u=u_\varepsilon\colon B_2\subset\mathbb R^n\to(-1,1)$, $n\geq2$,
  be a stable solution of $\varepsilon^2\Delta u=W'(u)$ with
  $W(t)=(1-t^2)^2/4$. Assume $\varepsilon^2|\nabla u|^2\leq 2W(u)$ in $B_2$,
  \[
    \int_{B_2}e_\varepsilon\,dx\leq E_0,\qquad
    e_\varepsilon=\frac{\varepsilon}{2}|\nabla u|^2+
       \frac{W(u)}{\varepsilon},\qquad
    \varepsilon|\nabla u|\geq c_0\quad\text{in } B_1\cap\{|u|\leq b\},
  \]
  with fixed $0<b<1$ and $c_0>0$. 
  
  Write $V_{\varepsilon,s}$ for the
  multiplicity-one varifold of $\Gamma_{\varepsilon,s}=B_1\cap\{u=s\}$.
  \par\medskip

The comparison of two levels in Corollary~\ref{cor:stationarity-levels}
is restricted to $[-b,b]$. The diffuse interface, however, involves
all the levels between the two wells. We show that its limit can be
read off from any one of the levels in $[-b,b]$.

Put $\mathscr{G} =G(n,n-1)$, $f(t)=\sqrt{2W(t)}=(1-t^2)/\sqrt2$ for
$|t|\leq1$, and $c_W=\int_{-1}^1 f(t)\,dt=2\sqrt2/3$.
With the convention of Hutchinson and Tonegawa~\cite[\S\S2.1--2.2]{HT},
the coarea formula gives, for $\Phi\in C_c(B_1\times \mathscr{G})$,
\[
  2V_\varepsilon^{\mathrm{HT}}(\Phi)
  =\int_{-1}^1 f(t)V_{\varepsilon,t}(\Phi)\,dt
  =\int_{B_1} f(u)|\nabla u|\,\Phi(x,P)\,dx .
\]
Here $P=I-\nu\otimes\nu$ and $\nu=\nabla u/|\nabla u|$ at regular points.
The last integrand is zero at critical points. Outside $[-b,b]$ the
varifolds in the integral need only be defined for almost every $t$.

\begin{corollary}[Comparison with the diffuse interface]\label{cor:diffuse-level}
Under the hypotheses of Corollary~\ref{cor:individual-levels}, for every
$\Phi\in C_c^1(B_1\times\mathcal G)$ and all sufficiently small
$\varepsilon>0$,
\begin{equation}\label{eq:diffuse-level}
  \sup_{|s|\leq b}
  \left|\frac{2}{c_W}V_\varepsilon^{\mathrm{HT}}(\Phi)
                   -V_{\varepsilon,s}(\Phi)\right|
     \leq C\varepsilon\|\Phi\|_{C^1},
\end{equation}
where $C$ depends only on $n,b,c_0$ and $E_0$.
Consequently, along the subsequence of Corollary~\ref{cor:stationarity-levels},
\[
  \frac{2}{c_W}V_\varepsilon^{\mathrm{HT}}\rightharpoonup V,
  \qquad
  \frac{1}{c_W}\left(\frac{\varepsilon}{2}|\nabla u|^2+
                  \frac{W(u)}{\varepsilon}\right)dx
        \rightharpoonup\|V\| \quad\text{in }B_1 ,
\]
where $V$ is the common stationary integral limit of the individual levels.
\end{corollary}

\begin{proof}
Write $A=1-u^2$, $z=\sqrt2\,\varepsilon\operatorname{arctanh}u$,
$R=|\nabla z|=\varepsilon|\nabla u|/f(u)$ and $d=1-R^2\in[0,1]$.

\smallskip
We first show that
\[
  \int_{B_1} f(u)\,dx\leq C\varepsilon,
  \qquad
  \int_{B_1} f(u)^3\,d\,dx\leq C\varepsilon^3 .
\]
Choose $0\leq\eta\leq1$ in $C_c^\infty(B_2)$ equal to one on $B_1$.
Testing $\varepsilon^2\Delta u=-uA$ with $\eta u$ and using
$A=A^2+u^2A$, we obtain, with all integrals over $B_2$,
\[
  \int\eta A\,dx
  =\int\eta\bigl(A^2+\varepsilon^2|\nabla u|^2\bigr)\,dx
   -\frac{\varepsilon^2}{2}\int u^2\Delta\eta\,dx
  \leq C\varepsilon .
\]
For the second bound, take $\eta A$ in the stability inequality \eqref{stability}.
Since $-\varepsilon^2\Delta A+W''(u)A=-A^2d$, integration by parts gives
\[
  \int\eta^2 A^3\,d\,dx\leq
    \varepsilon^2\int A^2|\nabla\eta|^2\,dx\leq C\varepsilon^3 .
\]
Thus Cauchy--Schwarz gives an estimate over the whole ball,
\begin{equation}\label{eq:diffuse-root}
  \int_{B_1}\frac{f(u)^2}{\varepsilon}\sqrt d\,dx
  \leq \frac1\varepsilon
     \left(\int_{B_1}f(u)\,dx\right)^{1/2}
     \left(\int_{B_1}f(u)^3\,d\,dx\right)^{1/2}
  \leq C\varepsilon .
\end{equation}

\ifdefined\ACDiffuseStandalone\newpage\fi
\smallskip
\noindent\emph{The flux through a prescribed level.}
Fix $s\in[-b,b]$. On each side of $\Gamma_{\varepsilon,s}$ we define
\[
 H_s(t)=
 \begin{cases}
  \displaystyle\int_{-1}^t f(r)\,dr,&t<s,\\[4pt]
  \displaystyle-\int_t^1 f(r)\,dr,&t>s .
 \end{cases}
\]
The two traces satisfy 
\begin{equation}\label{ApPfH}
\begin{gathered}
H_s(s^-)-H_s(s^+)=c_W \\ \textrm{and} \;\;\; 
|H_s(t)|\leq \frac{(1+t)^2}{\sqrt{2}} \leq \frac{\sqrt{2}}{(1-b)^2} f(t)^2 \;,\: \textrm{for} \;\: t < s.
\end{gathered}
\end{equation}
Indeed, for $t<s$ the integral is bounded by $C(1+t)^2$ and $1-t\geq1-b$. The other side is analogous.

Now set
\[
  Y(x):=R\nabla z\,\Phi(x,P)\quad\text{if } R>0,
  \qquad Y(x)=0\quad\text{if }R=0 .
\]
The factor $R$ makes $Y$ continuously differentiable also at critical
points. In fact, for $p\ne0$ the map
$p\mapsto |p|p\,\Phi(x,I-p\otimes p/|p|^2)$
has derivative bounded by $C|p|\|\Phi\|_{C^1}$ and extends with derivative
zero at $p=0$. Since $R\leq1$, Lemma~\ref{locallemma} at scale
$\varepsilon$ gives
\begin{equation}\label{ApPfY}
|\operatorname{div}Y|
  \leq C\|\Phi\|_{C^1}(1+|D^2z|)
  \leq C\|\Phi\|_{C^1}\left(1+\frac{\sqrt d}{\varepsilon}\right).
\end{equation}

Apply the divergence theorem to $H_s(u)Y$ separately in $\{u<s\}$
and $\{u>s\}$ inside $B_1$. The two outer normals on the common boundary
are $\nu$ and $-\nu$, and $Y$ vanishes near $\partial B_1$.
Since $Y\cdot\nu=R^2\Phi(x,P)$, adding the two identities, by \eqref{ApPfH} gives
\[
  c_W\int_{\Sigma_{\varepsilon,s}} R^2\Phi(x,P)\,d \mathcal{H}^{n-1}
  =\int_{B_1} f(u)|\nabla u|R^2\Phi(x,P)\,dx
     +\int_{B_1}H_s(u)\operatorname{div}Y\,dx .
\]
By $ \int_{B_1} f^2(u) dx \leq 2 \varepsilon E_0 $, \eqref{ApPfH} and \eqref{ApPfY}, the last term is bounded in absolute value by $C\|\Phi\|_{C^1}\bigl(\int_{B_1} f(u)^2\,dx+ \int_{B_1}\frac{f(u)^2}{\varepsilon}\sqrt d\,dx) 
\leq C\varepsilon\|\Phi\|_{C^1}$.
We may now replace $R^2$ by one in both integrals. Indeed, the proof of
Corollary~\ref{cor:individual-levels} and \eqref{eq:diffuse-root} give
\[
  \int_{\Gamma_{\varepsilon,s}}d\,dS\leq C\varepsilon^2,
  \qquad
  \int_{B_1}f(u)|\nabla u|d\,dx
      =\int_{B_1}\frac{f(u)^2}{\varepsilon}R d\,dx\leq \int_{B_1}\frac{f(u)^2}{\varepsilon}\sqrt d\,dx .
\]
$$ \Rightarrow \left| c_W\int_{\Sigma_{\varepsilon,s}} R^2\Phi(x,P)\,d \mathcal{H}^{n-1} - \int_{B_1} f(u)|\nabla u|R^2\Phi(x,P)\,dx  \right| \leq C \varepsilon \|\Phi\|_{C^1}, $$
$$ \left| \int_{\Sigma_{s,\varepsilon}} \Phi(x,P) d \mathcal{H}^{n-1} - \int_{\Sigma_{s,\varepsilon}} R^2 \Phi(x,P) d \mathcal{H}^{n-1} \right| \leq C || \Phi ||_{C^1} \varepsilon^2 $$
and $$ \left| \int_{B_1} f(u) | \nabla u| (1- R^2) \Phi(x,P) dx \right| \leq || \Phi ||_{C^1} \int_{B_1} \frac{ f^2(u)}{\varepsilon} \sqrt{d} dx \leq C \varepsilon . $$
So, by the triangle inequality we conclude.
This proves \eqref{eq:diffuse-level}.

\smallskip
\noindent\emph{Identification of the limit.}
Take $s=0$ in \eqref{eq:diffuse-level}. Along the subsequence on which $V_{\varepsilon,0}\rightharpoonup V$, by \eqref{eq:diffuse-level} and Corollary \ref{cor:stationarity-levels}, we obtain
$2V_\varepsilon^{\mathrm{HT}}(\Phi)/c_W\to V(\Phi)$ for $\Phi\in C_c^1$.
Since $\int_{B_1}f(u)|\nabla u|\,dx\leq E_0$, the convergence extends
by density to $C_c (B_1 \times \mathscr{G})$. Finally, for
$e_\varepsilon=\varepsilon|\nabla u|^2/2+W(u)/\varepsilon$ we have
\[
  0\leq e_\varepsilon-f(u)|\nabla u|
     =\frac{f(u)^2}{2\varepsilon}(1-R)^2
     \leq\frac{f(u)^2}{2\varepsilon}\sqrt d .
\]
By \eqref{eq:diffuse-root} the difference is $O(\varepsilon)$ in $L^1(B_1)$.
Testing with functions of $x$ alone, i.e. $ \Phi(x,P) = \phi(x), \; \phi \in C_c(B_1) $, gives the asserted convergence of energy measures. 
Moreover, $ \forall \Phi\in C_c(B_1 \times \mathscr{G}) $ we have $$ \left| \frac{1}{c_W} \int_{B_1 \times \lbrace R>0 \rbrace} \Phi(x,P) e_\varepsilon dx - \frac{2}{c_W} V_{\varepsilon}^{HT} ( \Phi) \right| \leq C \varepsilon || \Phi ||_{\infty}. $$ Hence the varifold associated with the normalized energy density also converges to $ V $.
 
\end{proof}

In the notation of Bethuel~\cite[\S1.10.1 and Theorem~1.11.1]{BethuelBook},
the limiting energy measure is therefore $\nu_*=c_W\|V\|$.
In particular, the diffuse interface and every level set in the transition region give rise to the same limiting varifold, after normalization. The advantage of \eqref{eq:diffuse-level} is that it provides a quantitative comparison for fixed $ \varepsilon $. The passage to subsequence is only needed to identify their common limit.

$ \\ $

\end{document}